\documentclass[12pt,twoside]{amsart}
\usepackage{mathrsfs}
\usepackage{amsmath,amsfonts,amssymb,amsthm,mathtools}
\usepackage{fancyhdr}
\usepackage{hyperref}
\usepackage{geometry}
\usepackage[mathscr]{eucal}

\hypersetup{pdftitle={Families of compact complex manifolds with a Kähler fibre},
  pdfauthor={Kefeng Liu and Yang Shen}}

\theoremstyle{plain}
\newtheorem{thm}{Theorem}[section]
\newtheorem{inthm}{Theorem}
\newtheorem{incorollary}[inthm]{Corollary}

\newtheorem{inremark}[inthm]{Remark}

\newtheorem{lemma}[thm]{Lemma}
\newtheorem{corollary}[thm]{Corollary}
\newtheorem{proposition}[thm]{Proposition}
\theoremstyle{remark}
\newtheorem{inexample}[inthm]{Example}
\newtheorem{remark}[thm]{Remark}

\newcommand{\cC}{\mathcal C}
\newcommand{\BK}{B_{\mathrm K}}
\newcommand{\R}{\mathbb R}
\newcommand{\C}{\mathbb C}
\newcommand{\Z}{\mathbb Z}
\newcommand{\Q}{\mathbb Q}
\newcommand{\PP}{\mathbb P}
\DeclareMathOperator{\rank}{rank}
\DeclareMathOperator{\tr}{tr}
\DeclareMathOperator{\Vol}{Vol}
\DeclareMathOperator{\im}{im}
\renewcommand{\bar}{\overline}

\renewcommand{\phi}{\varphi}

\begin{document}

\title{Families of compact complex manifolds with a Kähler fibre}
\author{Kefeng Liu}
\address{Mathematical Sciences Research Center, Chongqing University of Technology, Chongqing 400054, China; \newline
Department of Mathematics, University of California at Los Angeles, Los Angeles, CA 90095-1555, USA}
\email{liu@math.ucla.edu}

\author{Yang Shen}
\address{Mathematical Sciences Research Center, Chongqing University of Technology, Chongqing 400054, China}
\email{syliuguang2007@163.com}
\date{}

\begin{abstract}
For a proper holomorphic submersion with connected base and fibres, we prove
that if one fibre is K\"ahler with vanishing real first Chern class, then
every fibre belongs to Fujiki's class $\cC$. For any Beauville--Bogomolov
cover of the K\"ahler fibre, every other fibre admits a finite \'etale
cover of the same degree with a corresponding product decomposition.
The torus factor remains a torus, the strict Calabi--Yau factors are
Moishezon with trivial canonical bundle, and the symplectic factors are
bimeromorphic to irreducible holomorphic symplectic manifolds of the
original deformation types. We also prove that, when all fibres belong to $\cC$ and one
is K\"ahler, the K\"ahler locus is dense. Outside a countable union of
complex submanifolds of positive codimension in open subsets of the base,
all fibres are K\"ahler and $(1,1)$-projected Gauss--Manin transport
identifies their K\"ahler cones. If some K\"ahler fibre has $h^{2,0}=0$,
every fibre is Moishezon and the non-K\"ahler locus is closed analytic.
On the full component of the space of complex structures modulo isotopy
containing a given irreducible hyperk\"ahler structure, the period map
identifies the Hausdorff quotient with the period domain.
\end{abstract}
\maketitle
\parskip=5pt
\baselineskip=15pt
\tableofcontents

\setcounter{section}{-1}
\section{Introduction}\label{sec:introduction}

Throughout the paper, $B$ is a connected complex manifold and
\begin{equation}\label{intro:family}
 f:\mathcal X\longrightarrow B
\end{equation}
is a proper holomorphic submersion with connected fibres $X_t=f^{-1}(t)$.
By the stability theorem of Kodaira and Spencer \cite{ref32}, the K\"ahler locus
\begin{equation}\label{intro:kahler-locus}
 \BK=\{t\in B:X_t\text{ is K\"ahler}\}
\end{equation}
is open. In Hironaka's family of threefolds over a disc, every fibre over
the punctured disc is projective, whereas the central fibre is
Moishezon and non-K\"ahler \cite{ref27,ref6}. Demailly and P\u{a}un
conjectured that if $\BK\ne\varnothing$, then outside a countable
union of proper analytic subsets of $B$ all fibres are K\"ahler
and Gauss--Manin parallel transport along paths in the complement
identifies their K\"ahler cones
\cite[Conjecture~5.1]{ref19}.

If a single K\"ahler fibre has vanishing real first Chern class, we prove
that every fibre belongs
to Fujiki's class $\cC$, the class of compact complex manifolds
bimeromorphic to compact K\"ahler manifolds. Once all fibres belong
to $\cC$, we can control the exceptional parameters at which the
K\"ahler property fails. In particular, $\BK$ is dense whenever it
is nonempty.

For a compact K\"ahler manifold with vanishing real first Chern class,
the Beauville--Bogomolov decomposition gives a connected finite \'etale
cover that is a product of a torus, strict Calabi--Yau manifolds and
irreducible holomorphic symplectic manifolds \cite{ref7}. Here a strict
Calabi--Yau manifold $C$ is simply connected and compact K\"ahler,
with $d=\dim C\ge3$, $K_C\simeq\mathcal O_C$, and
$H^0(C,\Omega_C^p)=0$ for $0<p<d$. An irreducible holomorphic
symplectic manifold $S$ is simply connected and compact K\"ahler, with
$H^0(S,\Omega_S^2)=\C\sigma$ for an everywhere nondegenerate form $\sigma$.

\begin{inthm}\label{thm:one-fibre}
If $X_b$ is K\"ahler and $c_1(X_b)=0$ in $H^2(X_b,\R)$ for some
$b\in B$, then every fibre belongs to $\cC$. Furthermore, for any connected finite
\'etale cover $p_b:\widetilde X_b\to X_b$ with Beauville--Bogomolov
decomposition
\begin{equation}\label{intro:cover-product}
 \widetilde X_b\simeq T\times\prod_\alpha C_\alpha
                       \times\prod_\beta S_\beta ,
\end{equation}
each $X_s$ admits a connected finite \'etale cover
$p_s:\widetilde X_s\to X_s$ of degree $\deg p_b$ with
$$
 \widetilde X_s\simeq T_s\times\prod_\alpha C_{\alpha,s}
                         \times\prod_\beta S_{\beta,s}.
$$
Here $T_s$ is a complex torus of dimension $\dim T$, each
$C_{\alpha,s}$ is Moishezon of dimension $\dim C_\alpha$ with
trivial canonical bundle, and each $S_{\beta,s}$ is bimeromorphic
to an irreducible holomorphic symplectic manifold deformation
equivalent to $S_\beta$.
\end{inthm}


When $X_b$ is a torus, the identity cover gives Catanese's theorem
that every fibre is a torus \cite[Theorem~2.1]{ref14}. When $X_b$
is irreducible holomorphic symplectic, every fibre is bimeromorphic to
an irreducible holomorphic symplectic manifold of the same deformation
type. If such a model contains no rational curves, the fibre is
biholomorphic to it (Corollary~\ref{cor:no-curves}).

For a smooth family of compact holomorphically symplectic manifolds
over a disc, Soldatenkov and Verbitsky asked whether the central fibre
belongs to $\cC$ if every other fibre is hyperk\"ahler
\cite[Conjecture~1.2]{ref61}. 

In earlier work we proved that
a strongly Gauduchon limit of hyperk\"ahler manifolds is bimeromorphic to a compact hyperk\"ahler
manifold and used this result to prove Perego's conjecture on the
K\"ahlerness of certain moduli spaces of stable sheaves on K3 surfaces
\cite[Theorems~1 and~2]{ref42}, \cite[Conjecture~1.1]{ref52}.
Li proved that $X_0\in\cC$ if every fibre over a punctured disc is
K\"ahler with vanishing real first Chern class \cite[Theorem~1.2]{ref38}.
Under the same hypothesis he extends the product decomposition of a
chosen finite \'etale cover across the origin and obtains a bimeromorphic
hyperk\"ahler model for a limit of irreducible hyperk\"ahler manifolds
\cite[Theorems~4.4, 5.4 and~6.1]{ref38}.
His proof draws on Rao's mass estimates \cite{ref56} and our compactness
theorem for holomorphic maps of bounded energy \cite[Proposition~3.3]{ref42}.

In the proof of Theorem~\ref{thm:one-fibre} we recover the periods of the factors
of $\widetilde X_b$ from the top-degree period map $\Phi$ of the covering
family over a disc $\Delta$ through $b$. Near $b$, the cup product
embedding $\iota$ in \eqref{core:period-embedding} sends the tuple
of periods to $\Phi(t)$. Since $\im\iota$ is closed analytic, we have that 
$\Phi(\Delta)\subset\im\iota$, and the components of $\iota^{-1}\circ\Phi$
extend these periods to $\Delta$.

For a symplectic factor of Picard number zero at $b$, the extended
period gives a local hyperk\"ahler comparison family. With Rao's phase
estimate for divisor masses \cite[Lemma~3.1 and (3.6)]{ref56}, we adapt
Li's mass estimate for varying classes \cite[Proposition~3.3]{ref38},
requiring positive representatives and the $\partial\bar\partial$-lemma
only on a dense set of fibres. For pullbacks of K\"ahler forms from the
comparison family, the estimate bounds the energies of the marked
isomorphisms. Our compactness theorem \cite[Proposition~3.3]{ref42}
gives a meromorphic limit, and the normalized volume forms show that
the limit has degree one. For a Ricci-flat product metric on $\prod_i F_i$,
the mass estimate gives \eqref{core:projection-integrability} for the
projections onto the summands $\operatorname{pr}_i^*T_{F_i}$.
The projections extend holomorphically,
and the leaf spaces of their kernels give the factors
\cite[\S\S5.2--5.4]{ref38}.
For each strict Calabi--Yau factor, an integral polarization gives
uncountably many projective fibres, so every fibre of the factor family
is Moishezon by Rao's theorem \cite[Theorem~1.5]{ref56}.

In the full deformation space, the closure of the locus of products of
the prescribed types with symplectic factors of Picard number zero is
open and contains $\widetilde X_b$. By connectedness of $B$, every
$X_t$ admits a finite \'etale cover with the corresponding decomposition.

For $t\in\BK$ we denote the K\"ahler cone by
$\mathcal K(X_t)\subset H^{1,1}(X_t,\R)$. The Hodge projection
$P^{1,1}:H^2(X_t,\R)\to H^{1,1}(X_t,\R)$ induces the connection
\begin{equation}\label{intro:projected-connection}
 \nabla^{1,1}\alpha=P^{1,1}\bigl(\nabla^{\mathrm{GM}}\alpha\bigr)
\end{equation}
on the bundle of real $(1,1)$-classes. For either connection
$D=\nabla^{1,1}$ or $\nabla^{\mathrm{GM}}$, parallel transport
identifies the cones along a piecewise smooth path $\gamma$ in $\BK$
if
\begin{equation}\label{intro:cone-identification}
 \operatorname{PT}^{D}_{\gamma}
    \bigl(\mathcal K(X_{\gamma(0)})\bigr)
       =\mathcal K(X_{\gamma(1)}).
\end{equation}
For a family of compact K\"ahler manifolds, Demailly and P\u{a}un prove
this identity locally on the base for $D=\nabla^{1,1}$, away from a
countable union of proper analytic subsets \cite[Theorem~0.9 and \S5]{ref19}.

\begin{inthm}\label{thm:boundary}
If $m=\dim_{\C}B\ge1$, there is a countable union $E$ of complex
submanifolds of positive codimension in open subsets of $B$ such that
$$
 \{s\in\partial\BK:X_s\in\cC\}\subset E .
$$
For $m=1$, $E$ is at most countable. If all fibres belong to $\cC$
and $\BK\ne\varnothing$, then $B\setminus\BK\subset E$.
In particular, $\BK$ is dense and
$\dim_{\mathrm H}(B\setminus\BK)\le 2m-2$. Under these hypotheses,
along every piecewise
smooth path in $B\setminus E$, $\nabla^{1,1}$-parallel transport
identifies the K\"ahler cones.
\end{inthm}

If a boundary point $s$ with $X_s\in\cC$ lay outside $E$, the
criterion of Hacon, Li and Xie would give a rational curve
$C\subset X_s$ on which every nef class has degree zero
\cite[Corollary~1.4]{ref26}. Both $C$ and a K\"ahler modification
of $X_s$ extend locally, the former as an effective cycle. Transport
of a nearby K\"ahler class then gives a nef class of positive degree
on $C$.

\begin{incorollary}\label{thm:calabi-yau-locus}
If $X_b$ is K\"ahler with vanishing real first Chern class for some
$b\in B$, then $\BK$ is open and dense. For $\dim B>0$, we have that
$B\setminus\BK\subset E$ and \eqref{intro:cone-identification} holds
for $D=\nabla^{1,1}$ along every piecewise smooth path in $B\setminus E$,
where $E$ is as in Theorem~\ref{thm:boundary}.
\end{incorollary}
\begin{proof}
By Theorem~\ref{thm:one-fibre}, all fibres belong to $\cC$.
For $\dim B>0$ the assertions follow from K\"ahler stability and
Theorem~\ref{thm:boundary}. For $\dim B=0$ we have $\BK=B=\{b\}$.
\end{proof}

\begin{inremark}
Over a curve, Corollary~\ref{thm:calabi-yau-locus} proves
the assertion of the Demailly--P\u{a}un conjecture about the K\"ahler
locus under its hypotheses. The choice of connection matters
for the cones. On a K3 twistor disc the K\"ahler class of the initial
hyperk\"ahler metric loses type $(1,1)$ under full Gauss--Manin
parallel transport.
\end{inremark}

By Verbitsky's global Torelli theorem, the period map identifies the
Hausdorff quotient of each connected component of hyperk\"ahler
Teichm\"uller space with the period domain \cite{verbitsky-torelli},
\cite[Theorem~3.1]{looijenga-teich}. For an irreducible holomorphic
symplectic manifold $X=(M,J)$, we denote by $\mathcal T_0$ the connected
component of $[J]$ in the space of all complex structures on $M$ modulo
isotopy, by $\mathcal T_{0,\mathrm K}$ its K\"ahler locus, and by
$\mathcal D_M$ the marked period domain.

\begin{inthm}\label{cor:period-quotient}
The K\"ahler locus $\mathcal T_{0,\mathrm K}$ is connected. The
inclusion $\mathcal T_{0,\mathrm K}\hookrightarrow \mathcal T_{0}$ and
the period map $\mathcal{P}:\mathcal T_{0,\mathrm K}\to\mathcal D_M$ induce isomorphisms
\begin{equation}\label{bdy:hausdorff-quotient}
 (\mathcal T_{0,\mathrm K})_{\mathrm{Haus}}\longrightarrow
 (\mathcal T_0)_{\mathrm{Haus}}\longrightarrow\mathcal D_M,
\end{equation}
where the subscript denotes the universal Hausdorff quotient.
Any two points of $\mathcal T_0$ with the same period represent
bimeromorphic manifolds. Every point of $\mathcal T_{0}$ over a period of Picard number
zero is hyperk\"ahler.
\end{inthm}

\begin{incorollary}\label{cor:full-kahler-locus}
If $X_b$ is simply connected for some $b\in\BK$ and satisfies
$c_1(X_b)=0$ in $H^2(X_b,\R)$ and
$\dim X_b=2h^{2,0}(X_b)+3h^{3,0}(X_b)$, then $\BK=B$.
\end{incorollary}

\begin{proof}
Since $X_b$ is simply connected, the cover in \eqref{intro:cover-product}
has degree one and there is no torus factor of positive dimension.
By the K\"unneth formula,
\[
 0=\dim X_b-2h^{2,0}(X_b)-3h^{3,0}(X_b)
  =\sum_\beta(\dim S_\beta-2)
   +\sum_{\alpha:\,\dim C_\alpha>3}\dim C_\alpha .
\]
Thus $\dim S_\beta=2$ and $\dim C_\alpha=3$. By
Theorem~\ref{thm:one-fibre}, $X_s\simeq\prod_\alpha C_{\alpha,s}
\times\prod_\beta S_{\beta,s}$ for every $s\in B$.
The surface factors $S_{\beta,s}$ are bimeromorphic to K3 surfaces, hence K\"ahler.
The threefold factors $C_{\alpha,s}$ are K\"ahler by Li's theorem
\cite[Theorem~1.2]{li-threefold} applied to the disc families of
Section~\ref{core:sec-extension}.
\end{proof}

When $h^{2,0}$ vanishes, integral classes give a global description
of the non-K\"ahler locus.

\begin{inthm}\label{thm:ample}
If all fibres belong to $\cC$, $\BK\ne\varnothing$, and
$h^{2,0}(X_s)=0$ for some $s\in B$, then $B\setminus\BK$ is a
proper closed analytic subset of $B$. If in addition the monodromy of
$\Lambda$ is finite, there is a countable union $F$ of proper closed
analytic subsets of $B$ containing $B\setminus\BK$ such that
\eqref{intro:cone-identification} holds for $D=\nabla^{\mathrm{GM}}$
along every piecewise smooth path in $B\setminus F$.
\end{inthm}

Here $H^2(X_t,\R)=H^{1,1}(X_t,\R)$ on every fibre, so a K\"ahler
cone contains an integral ample class. On a coordinate polydisc the
ample locus of each flat integral class is analytic Zariski open,
as in the proof of \cite[Proposition~19]{kollar-ample}. The intersection of their
complements is the non-K\"ahler locus and is independent of the
marking. Over a disc, Rao, Li, K.~Wang and M.~Wang showed that the
projective locus is either at most countable or dense and Zariski open
\cite[Appendix, Corollary~A.5]{ref56}.

\begin{incorollary}\label{cor:moishezon-seed}
If some K\"ahler fibre satisfies $h^{2,0}=0$, then every fibre is
Moishezon and the conclusions of Theorem~\ref{thm:ample} hold.
\end{incorollary}

Indeed, the nearby fibres are projective, and Rao's specialization
theorem \cite[Theorem~1.5]{ref56} propagates the Moishezon property
along discs. The following example shows that the global assertion
about the cones can fail for infinite monodromy.

\begin{inexample}\label{ex:monodromy}
There is a proper holomorphic submersion over a connected complex
manifold $B$ with projective rational surface fibres and infinite
monodromy on $\Lambda$. For every countable union $F$ of proper
closed analytic subsets of $B$, some piecewise smooth path in
$B\setminus F$ violates \eqref{intro:cone-identification} for
$D=\nabla^{\mathrm{GM}}$.
\end{inexample}

In this family the centre of a blowup moves on a rational elliptic
surface. The cone changes when the centre meets the zero section,
and translation by a section of infinite order gives infinitely many
such loci on the covering space. Since $h^{2,0}=0$, the full and
projected connections agree here. The example thus rules out a
global choice of the exceptional sets in \cite[Theorem~0.9]{ref19}
on an arbitrary base. In their proof Demailly and P\u{a}un shrink
the base to trivialize the cohomology local systems \cite[p.~1271]{ref19}.

The paper is organized as follows.
Sections~\ref{core:sec-products} and~\ref{core:sec-periods} give the
mass estimates, periods and polarizations used in
Section~\ref{core:sec-extension} to prove Theorem~\ref{thm:one-fibre}.
Section~\ref{bdy:section} proves Theorems~\ref{thm:boundary}
and~\ref{cor:period-quotient}. Section~\ref{sec:ample} studies ample classes and constructs
Example~\ref{ex:monodromy}.

\medskip
\noindent\textbf{Acknowledgements.}\enspace
We thank Sheng Rao for explaining to us in person how he bounds divisor
masses by a scalar phase estimate
\cite[Lemma~3.1, equation~(3.6), and Proposition~3.4]{ref56}.
We use his argument in \S\ref{core:sec-mass} to bound the Gauduchon
masses of positive currents.

We used AI tools from OpenAI to assist with the exposition, to check
steps in the arguments, and to locate references. We take full
responsibility for the mathematical content and the final text.

\section{Compact leaves and mass estimates}\label{core:sec-products}

\subsection{Recovering a product from its leaves}

\begin{proposition}\label{core:product}
For a proper holomorphic submersion $f:\mathcal X\to\Delta$ with
connected fibres, we assume the following:

(1) The relative tangent bundle has a holomorphic splitting
\begin{equation}\label{core:tangent-splitting}
 T_{\mathcal X/\Delta}=\bigoplus_{i=1}^{r}E_i,
 \qquad G_i=\bigoplus_{k\ne i}E_k,
\end{equation}
where each $E_i$ and each $G_i$ is integrable and has positive rank;

(2) For a sequence of distinct parameters $t_j\to0$,
there are product decompositions
$$
 \mathcal X_{t_j}\simeq F_{1,j}\times\cdots\times F_{r,j}
$$
with projections $\pi_{i,j}:\mathcal X_{t_j}\to F_{i,j}$.
Under these decompositions $E_i|_{\mathcal X_{t_j}}$ is the
$i$th tangent summand $\pi_{i,j}^*T_{F_{i,j}}$, so the fibres of
$\pi_{i,j}$ are the $G_i$-leaves;

(3) For a fixed smooth Hermitian metric $h$ on $\mathcal X$
and each $i$, there is a constant $C_i$ such that
$$
 \operatorname{Vol}_h\bigl(\pi_{i,j}^{-1}(y)\bigr)\le C_i
 \qquad\text{for every $j$ and every $y\in F_{i,j}$.}
$$
Then after shrinking $\Delta$ about $0$, there are proper holomorphic
submersions $p_i:\mathcal Q_i\to\Delta$ with connected fibres and
a biholomorphism over $\Delta$
$$
 (q_1,\ldots,q_r):\mathcal X\xrightarrow{\ \sim\ }
 \mathcal Q_1\times_\Delta\cdots\times_\Delta\mathcal Q_r .
$$
The fibres of $q_i$ are precisely the $G_i$-leaves. For each $t_j$
in the smaller disc, there is a unique biholomorphism
$u_{i,j}:(\mathcal Q_i)_{t_j}\to F_{i,j}$ such that
$\pi_{i,j}=u_{i,j}\circ q_i|_{\mathcal X_{t_j}}$.
\end{proposition}

\begin{proof}
We first show that the $G_i$-leaf through any point
$x\in\mathcal X_0$ is compact for fixed $i$. Choose $x_j\in\mathcal X_{t_j}$
tending to $x$ and let $L_j$ be the leaf through $x_j$.
These leaves are compact in the product fibres and have uniformly
bounded volume. Since $f$ is proper, they lie in a common compact
set. By Bishop's theorem \cite{ref9}, in its cycle-space formulation
\cite[Theorem~1]{ref5}, a subsequence of the $L_j$ converges to an
effective cycle $Z$ in $\mathcal X_0$ with $x\in|Z|$.

In a foliation chart $(z,w,t)$, if a point $(z_j,w_j,t_j)\in L_j$
tends to $(z_0,w_0,0)$, then $(z,w_j,t_j)\in L_j$ for every $z$
in the plaque, and passing to the limit puts the whole plaque
$(z,w_0,0)$ in $|Z|$. Conversely every point of $|Z|$ arises as
such a limit, so in a smaller central chart the support has the form
$P\times A$, with $P$ the plaque polydisc and $A$ the analytic
intersection of $|Z|$ with a transversal. Since $Z$ and $P$ both
have dimension $\rank G_i$, the set $A$ is discrete, and the
connected components of $|Z|$ are leaves. The leaf through $x$ is
therefore compact.

To compute the holonomy of a loop in a central $G_i$-leaf, we
choose a local holomorphic section $\sigma$ of $f$ through the
base point of the loop. As a transversal in $\mathcal X$ we take
the union of the small $E_i$-plaques through $\sigma(t)$.
In coordinates on this transversal we can write the holonomy on a
fixed polydisc as
$$
(w,t)\longmapsto(h(w,t),t).
$$
For all large $j$, a point of the transversal at $t_j$ and its
image lie on the same $G_i$-leaf and in the same $E_i$-plaque.
In the product $\mathcal X_{t_j}$ an $E_i$-leaf meets a
$G_i$-leaf in exactly one point. We therefore have $h(w,t_j)=w$
for every $w$ in the polydisc. Fixing $w$ and applying the
identity theorem in $t$, we get $h(w,t)=w$ on the whole
transversal. Every central leaf has trivial holonomy in the total space.

By Reeb stability \cite[Theorem~2.9]{ref46}, each central leaf has
arbitrarily small saturated neighbourhoods fibred by compact leaves
with trivial holonomy. Cover $\mathcal X_0$ by finitely many of
these neighbourhoods. By properness we can choose a smaller disc
$\Delta'$ about $0$ whose inverse image lies in their union.
After shrinking the disc for all $i$, we form the leaf spaces
$\mathcal Q_i=\mathcal X/G_i$ as in Li's proof of
\cite[Theorem~5.4]{ref38}. The transversals give local holomorphic
charts. To separate the points corresponding to two distinct leaves,
we first take disjoint neighbourhoods of the two compact leaves and
then choose a saturated neighbourhood of each leaf inside its own
neighbourhood, using stability once more. Since the quotient map
$q_i:\mathcal X\to\mathcal Q_i$ is open, the images of a countable
basis of $\mathcal X$ form a basis of $\mathcal Q_i$. In transversal
coordinates both $q_i$ and the induced map
$p_i:\mathcal Q_i\to\Delta$ are holomorphic submersions. The
fibres of $p_i$ are connected since
$(\mathcal Q_i)_t=q_i(\mathcal X_t)$, and $p_i$ is proper since
$p_i^{-1}(K)=q_i(f^{-1}(K))$ for every compact $K\subset\Delta$.

We now take the product of the quotient maps over $\Delta$,
$$
q=(q_1,\ldots,q_r):
\mathcal X\longrightarrow Y=\mathcal Q_1\times_\Delta\cdots\times_\Delta\mathcal Q_r.
$$
The vertical differential of $q$ has kernel $\bigcap_i G_i$,
which is zero by the splitting \eqref{core:tangent-splitting}. Since the
relative dimensions agree and $q$ induces the identity on the
base, $q$ is a local biholomorphism. It is also proper, since
$f$ is proper and $Y$ is Hausdorff. To see that $Y$ is connected,
observe that its connected components have open images under the
submersion $Y\to\Delta$. These images are disjoint because each fibre
is a product of connected manifolds. They cover the connected disc, so
there is only one component. The image of $q$ is nonempty, open and closed in $Y$, so $q$
is a finite covering of $Y$. To find its degree we can work on any
one of the product fibres
$\mathcal X_{t_j}$. There $q_i$ and the given factor projection have
the same fibres, and local holomorphic sections identify their targets
by a unique biholomorphism. The product of these identifications makes
$q|_{\mathcal X_{t_j}}$ a biholomorphism, so the covering has one sheet.
\end{proof}

In our applications the $G_i$-leaves in the product fibres all
represent one marked homology class $\Gamma_i$. Put $r_i=\rank G_i$
and suppose that $\beta_i$ is a smooth fibrewise closed $2r_i$-form
strictly positive on the complex planes $G_i$. On these planes
$\beta_i$ is a positive smooth multiple of the Hermitian volume form,
and over a compact subdisc the factor has a positive minimum
$C_i^{-1}$ by properness. Integrating over a leaf
$L\subset\mathcal X_t$ gives
\begin{equation}\label{core:leaf-volume}
\Vol(L)\le C_i\int_L\beta_i
=C_i\langle[\beta_i|_{\mathcal X_t}],\Gamma_i\rangle .
\end{equation}
The pairing with $\Gamma_i$ varies continuously over the subdisc, so
\eqref{core:leaf-volume} gives the uniform bound required in
Proposition~\ref{core:product}. If a fibrewise closed relative
$r_i$-form $\Xi_i$ restricts to a nowhere vanishing top form on
$G_i$, we may take
$$
\beta_i=(\sqrt{-1})^{r_i^2}\Xi_i\wedge\overline{\Xi_i}.
$$

\subsection{Gauduchon masses}\label{core:sec-mass}

On a compact connected complex manifold of dimension $n\ge2$,
Gauduchon's theorem \cite{ref25} gives a positive generator of the
kernel of the elliptic operator
$$
u\longmapsto
\frac{\sqrt{-1}\partial\bar\partial(uk^{n-1})}{k^n}
$$
associated with a Hermitian form $k$. For a smooth family $k_t$,
we normalize the positive generator by
$\int_{\mathcal Z_t}u_t k_t^n=1$. The kernels have constant dimension
one, so elliptic theory with parameters gives smooth dependence of
$u_t$ on $t$. The forms
$h_t=u_t^{1/(n-1)}k_t$ are Gauduchon \cite[Lemma~3.1]{ref38}.
In dimension one every Hermitian form is Gauduchon.

For K\"ahler forms in a fixed integral class, Popovici obtained a
mass bound from the Green operator in degree $(0,1)$ when
$h^{0,1}$ is constant \cite[proof of Proposition~2.2,
equation~(13), preprint version]{pop-mass}.
For a sequence of fibres we estimate the masses of currents with
bounded real classes using the Green operator in either degree $(0,1)$ or
$(0,2)$.

\begin{lemma}\label{core:mass-sequence}
In a proper holomorphic submersion $\mathcal Z\to\Delta$ with
connected fibres of dimension $n\ge1$, let $t_j\to s$ be a
sequence such that $\mathcal Z_{t_j}$ satisfies the
$\partial\bar\partial$-lemma and, for some $q\in\{1,2\}$,
$$
h^{0,q}(\mathcal Z_{t_j})=h^{0,q}(\mathcal Z_s)
$$
for all sufficiently large $j$. If $T_j$ are closed positive
$(1,1)$-currents on $\mathcal Z_{t_j}$ with bounded marked
de Rham classes, then every smooth family of Gauduchon metrics $h_t$
near $s$ satisfies
$$
\sup_{j\gg1}\int_{\mathcal Z_{t_j}}T_j\wedge h_{t_j}^{n-1}<\infty.
$$
\end{lemma}

\begin{proof}
For $n=1$ the mass is $\langle[T_j],[\mathcal Z_{t_j}]\rangle$,
which is bounded since the fundamental class is fixed in the marking.
For $n\ge2$ we choose smooth closed real two-forms representing a
basis of the marked cohomology. The linear combinations $\zeta_j$
representing $[T_j]$ then have bounded coefficients and are uniformly
bounded in every smooth norm. Since $\zeta_j-T_j$ is $d$-exact
as a current, its $(0,2)$-component $\zeta_j^{0,2}$ is
$\bar\partial_j$-exact as a current and hence also as a smooth form
by the Dolbeault isomorphism for currents.

We take the minimal solution of $\bar\partial_j b_j=\zeta_j^{0,2}$.
In terms of the Green operators $G_{k,j}$ of the $\bar\partial_j$-Laplacian
on $(0,k)$-forms for $h_{t_j}$, we have
\begin{equation}\label{core:green-solution}
b_j=\bar\partial_j^*G_{2,j}\zeta_j^{0,2}
=G_{1,j}\bar\partial_j^*\zeta_j^{0,2},
\end{equation}
where the second equality follows by commuting $\bar\partial_j^*$
with the Green operators. With $k=h^{0,q}(\mathcal Z_s)$, continuity
of the eigenvalues in degree $(0,q)$, numbered from one with
multiplicity, gives
$\lambda_{k+1}^{(q)}(t_j)\to\lambda_{k+1}^{(q)}(s)>0$.
The hypothesis on $h^{0,q}$ makes $\lambda_{k+1}^{(q)}(t_j)$ the
first positive eigenvalue for all large $j$. Hence $G_{q,j}$ is
uniformly bounded in $L^2$. For $q=2$ we use the first expression
for $b_j$ in \eqref{core:green-solution} and for $q=1$ the second;
in either case the standard elliptic estimates with parameters bound
$b_j$ in every $C^m$ norm.

Subtracting $d(b_j+\bar b_j)$ from $\zeta_j$ removes its $(0,2)$-
and $(2,0)$-parts and leaves a uniformly bounded real closed
$(1,1)$-form $\theta_j$ representing $[T_j]$. By the
$\partial\bar\partial$-lemma for currents on $\mathcal Z_{t_j}$,
$T_j-\theta_j$ is $\partial\bar\partial$-exact, so the Gauduchon
condition gives
$$
\int_{\mathcal Z_{t_j}}T_j\wedge h_{t_j}^{n-1}
=\int_{\mathcal Z_{t_j}}\theta_j\wedge h_{t_j}^{n-1},
$$
whose right-hand side is bounded.
\end{proof}

For a smoothly varying real class we adapt the proof of Li's mass
estimate \cite[Proposition~3.3]{ref38}. In Li's proposition every fibre
over the punctured disc is K\"ahler, the class has type $(1,1)$ there,
and it is pseudoeffective on a dense set. In the next lemma the
$\partial\bar\partial$-lemma and the existence of a positive
representative are both required only on the dense set. For divisors in a
fixed horizontal irreducible component of the relative
cycle space, Rao gives the mass formula in \cite[equation~(3.6)]{ref56}.
Li gives a corresponding mass formula for a fixed integral class on projective
fibres in \cite[equation~(5.8)]{ref37}.

\begin{lemma}\label{core:mass-dense}
For a proper holomorphic submersion $\pi:\mathcal Z\to\Delta$
with connected fibres of dimension $n\ge1$, let $h_t$ be a smooth
family of Gauduchon metrics and $a$ a smooth section of the real
vector bundle associated with the local system $R^2\pi_*\R$. If, on a dense subset
$U\subset\Delta$, the fibres satisfy the $\partial\bar\partial$-lemma
and $a(t)$ admits a closed positive $(1,1)$-current representative,
then for every $\Delta'\Subset\Delta$ there is a constant
$C_{\Delta'}$ such that every such representative $T_t$ satisfies
$$
\int_{\mathcal Z_t}T_t\wedge h_t^{n-1}\le C_{\Delta'}
\qquad(t\in U\cap\Delta').
$$
\end{lemma}

\begin{proof}
Near any point of the base we choose a coordinate $t$ centred there.
From a differentiable trivialization over this disc we obtain closed
real two-forms $\eta_1,\ldots,\eta_b$ on $\mathcal Z$ whose
restrictions to the fibres form a flat cohomology basis. We represent
$a(t)$ by
$$
\zeta_t=\sum_{\ell=1}^b c_\ell(t)\eta_\ell|_{\mathcal Z_t},
$$
with smooth real coefficients $c_\ell$. The absolute forms
$\eta_\ell^{0,2}$ are $\bar\partial$-closed. Under the Leray
isomorphism over the Stein disc their classes define sections of
$F=R^2\pi_*\mathcal O_{\mathcal Z}$, and hence a morphism
$$
\chi:\mathcal O_\Delta^b\longrightarrow F/F_{\rm tor}.
$$
Outside a discrete set, $F$ is locally free, base change holds and
$\chi$ has constant rank. At points of $U$ in this open set,
the $(1,1)$-representative of $a(t)$ gives
$[\zeta_t^{0,2}]=0$ in $H^2(\mathcal Z_t,\mathcal O_{\mathcal Z_t})$,
so the coefficient vector $c(t)=(c_1(t),\ldots,c_b(t))$ lies
in $\ker\chi(t)$. The image sheaf of $\chi$ is torsion-free on a smooth curve and
therefore locally free. In particular, $\mathcal V=\ker\chi$ is a
subbundle of $\mathcal O_\Delta^b$. The image of $c$ in the quotient
bundle $\mathcal O_\Delta^b/\mathcal V$ vanishes on $U$
away from the discrete exceptional set and hence, by continuity,
on the whole disc.

Choose a local holomorphic frame $v_1,\ldots,v_r$ of $\mathcal V$
and write $c=\sum_j u_jv_j$, with $u_j$ smooth. Each form
$\sum_\ell v_{j\ell}\eta_\ell^{0,2}$ represents a torsion section of
$F$. After shrinking the disc we may assume that $F_{\rm tor}$ is
supported at most at $0$; a single power $t^N$ then annihilates all
these sections, and the Leray isomorphism together with the Dolbeault
resolution produces smooth absolute $(0,1)$-forms $b_j$ with
$$
\bar\partial b_j=t^N\sum_\ell v_{j\ell}\eta_\ell^{0,2}.
$$
On restriction to $\mathcal Z_t$ the coefficients $u_j(t)$ are
constant, so $b_t=\sum_j u_j(t)b_j|_{\mathcal Z_t}$ satisfies
$\bar\partial_t b_t=t^N\zeta_t^{0,2}$.

For $t\ne0$ the closed real $(1,1)$-form
$$
\theta_t=\zeta_t-d_t\bigl(t^{-N}b_t+\bar t^{-N}\overline{b_t}\bigr)
$$
represents $a(t)$. Its Gauduchon integral is
\begin{equation}\label{core:finite-pole-mass}
m(t):=\int_{\mathcal Z_t}\theta_t\wedge h_t^{n-1}
     =A(t)+2\operatorname{Re}\bigl(t^{-N}B(t)\bigr),
\end{equation}
where
$$
A(t)=\int_{\mathcal Z_t}\zeta_t^{1,1}\wedge h_t^{n-1},
\qquad B(t)=-\int_{\mathcal Z_t}\partial_t b_t\wedge h_t^{n-1}.
$$
Here $A$ is real, and both $A$ and $B$ are smooth across $0$.
At each $t\in U\setminus\{0\}$ choose a closed positive
$(1,1)$-current $T_t$ representing $a(t)$. For every such choice,
$T_t-\theta_t$ is $\partial_t\bar\partial_t$-exact by the
$\partial\bar\partial$-lemma, and since
$\partial_t\bar\partial_t h_t^{n-1}=0$,
\begin{equation}\label{core:positive-mass}
m(t)=\int_{\mathcal Z_t}T_t\wedge h_t^{n-1}\ge0 .
\end{equation}
Since $m$ is continuous and nonnegative on the dense set
$U\cap\Delta^\circ$, it is nonnegative on the punctured disc.

For the term $2\operatorname{Re}(t^{-N}B(t))$ in \eqref{core:finite-pole-mass} we use
the phase estimate of Rao and Li
\cite[Lemma~3.1]{ref56}, \cite[Lemma~4.1]{ref37},
\cite[Lemma~3.2 and Proposition~3.3]{ref38}.
If $N=0$, \eqref{core:finite-pole-mass} already bounds $m$ near
$0$. For $N>0$, the Taylor polynomial of $B$ of total degree
$N-1$ in $t,\bar t$ contributes a real trigonometric polynomial
$p_r$ to $2\operatorname{Re}(t^{-N}B(t))$ on $|t|=r$.
The frequencies $\alpha-\beta-N$ of the monomials
$t^\alpha\bar t^\beta/t^N$, with $\alpha+\beta<N$, range from
$1-2N$ to $-1$. Taking the real part gives $p_r$ mean zero and
degree at most $2N-1$. The Taylor remainder is $O(r^N)$, so
$m-p_r$ is bounded independently of $r$.

Since $m\ge0$ on the punctured disc by \eqref{core:positive-mass},
the negative part $p_r^-$ is uniformly bounded. The zero mean gives
$\int_0^{2\pi}|p_r|=2\int_0^{2\pi}p_r^-$, so all Fourier coefficients
of $p_r$ are bounded; the degree bound $\deg p_r\le 2N-1$ then
bounds $p_r$, and hence $m$, uniformly near $0$.
If $0\in U$, we take any positive representative there. Its mass
is finite, and the Gauduchon pairing gives the same mass for every
other positive representative of $a(0)$. We obtain $C_{\Delta'}$
by covering $\overline{\Delta'}$ with finitely many such neighbourhoods.
\end{proof}

\section{Periods and polarizations of the factors}\label{core:sec-periods}

This section recovers the periods of the factors of a product fibre
from its top-degree period line and extends them across the disc,
including the parameters where the product decomposition itself has not
yet been extended. On a strict Calabi--Yau factor the same marking
carries an integral polarization.

\subsection{Periods and comparison families}

\begin{lemma}\label{core:trivial-line}
For a holomorphic line bundle $L$ on $\mathcal X$, the locus
$Z(L)=\{t\in B:L|_{X_t}\simeq\mathcal O_{X_t}\}$ is closed analytic.
If $Z(L)$ contains a nonempty open set, then $f_*L$ is a line bundle
and the evaluation map $f^*f_*L\to L$ is an isomorphism.
\end{lemma}

\begin{proof}
On a compact connected fibre, nonzero sections of $L_t$ and $L_t^{-1}$
have nonzero constant product. Thus $Z(L)$ is the intersection of the
two cohomology jump loci $h^0(X_t,L_t^{\pm1})\ge1$. If it contains
a nonempty open set, it equals $B$ by connectedness. Grauert's theorem
then gives base change for $f_*L$, and evaluation is an isomorphism
on every fibre.
\end{proof}

For the rest of this subsection, $f:\mathcal X\to\Delta$ is a proper holomorphic
submersion with connected fibres. At $b\in\Delta$ we fix an isomorphism
\begin{equation}\label{core:initial-product}
\mathcal X_b\simeq T\times\prod_\alpha C_\alpha\times\prod_\beta S_\beta,
\end{equation}
where $T$ is the full torus factor, the $C_\alpha$ are strict Calabi--Yau
manifolds, and the $S_\beta$ are irreducible holomorphic symplectic
manifolds. We display only factors of positive dimension. We fix a
differentiable marking, so that on every fibre we can work in the same ring
$H^*(\mathcal X_b,\Z)$ with the K\"unneth summands of
\eqref{core:initial-product}.

\begin{proposition}\label{core:periods}
There is a closed discrete set $D\subset\Delta$, with $b\notin D$, such
that over $\Delta^\circ=\Delta\setminus D$ the family is the fibre product
of labelled smooth proper families deforming the factors of
\eqref{core:initial-product}. Each factor family admits a nowhere vanishing
relative top form over $\Delta^\circ$.

The marked top-degree period lines of the factors extend holomorphically to
$\Delta$. For the torus and symplectic factors, these extensions determine
holomorphic maps into the respective period domains on all of $\Delta$.
\end{proposition}

\begin{proof}
If $\mathcal X_b$ is a point, $f$ is an isomorphism and we take
$D=\varnothing$. In positive dimension, write $F_i$ for the factors in
\eqref{core:initial-product}. We first construct the product decomposition
near $b$. The product of the Kuranishi families of the $F_i$ deforms
$\mathcal X_b$, so by completeness we can choose a classifying map of germs
$$
 \varphi:\prod_i\operatorname{Def}(F_i)\longrightarrow
                  \operatorname{Def}(\mathcal X_b).
$$
Under the Kodaira--Spencer identifications, $d\varphi_0$ is the sum of the
pullbacks $H^1(F_i,T_{F_i})\to H^1(\mathcal X_b,T_{\mathcal X_b})$. The only
other K\"unneth summands are $H^0(F_i,T_{F_i})\otimes H^1(F_j,\mathcal
O_{F_j})$ with $i\ne j$. Every such pair contains a non-torus factor $F$,
for which both $H^0(F,T_F)$ and $H^1(F,\mathcal O_F)$ vanish. Thus
$d\varphi_0$ is an isomorphism. The factors and their product are compact
K\"ahler with trivial canonical bundle, so their Kuranishi bases are smooth
\cite[Theorem~3.3]{ref1}. By the inverse function theorem $\varphi$ is an
isomorphism of germs. We compose a classifying map for $f$ at $b$ with
$\varphi^{-1}$ and pull back the product family by this composite to obtain
$f$ near $b$. After shrinking the neighbourhood the factors retain their
respective types \cite[Lemma~4.1]{ref38}.

By Lemma~\ref{core:trivial-line},
$K_{\mathcal X/\Delta}\simeq f^*f_*K_{\mathcal X/\Delta}$.
Since $\operatorname{Pic}(\Delta)=0$, we can choose a generator of the
direct image on the whole disc. Its pullback is a nowhere vanishing relative
top form $\tau$ on $\mathcal X$. Writing $n=\dim\mathcal X_b$, we obtain
from $\tau$ the total period map, holomorphic by relative de Rham theory,
\begin{equation}\label{core:top-period}
\Phi:\Delta\longrightarrow\PP H^n(\mathcal X_b,\C),\qquad
t\longmapsto\C[\tau_t].
\end{equation}
Indeed $\tau_t$ is closed, and $\int_{\mathcal
X_t}(\sqrt{-1})^{n^2}\tau_t\wedge\bar\tau_t>0$ gives $[\tau_t]\ne0$ on
every fibre.

For $g=\dim T$, $d_\alpha=\dim C_\alpha$ and $2m_\beta=\dim S_\beta$, we
write $V=H^1(T,\C)$ and denote by $Q_\beta\subset\PP H^2(S_\beta,\C)$ the
isotropic quadric of the Beauville--Bogomolov form $q_\beta$. In the marking
of \eqref{core:initial-product}, cup product defines the map
\begin{equation}\label{core:period-embedding}
\begin{aligned}
\iota:\ \operatorname{Gr}(g,V)\times
 \prod_\alpha\PP H^{d_\alpha}(C_\alpha,\C)
 \times\prod_\beta Q_\beta
&\longrightarrow\PP H^n(\mathcal X_b,\C),\\
\bigl(W,(\ell_\alpha),([v_\beta])\bigr)
&\longmapsto(\det W)\prod_\alpha\ell_\alpha\prod_\beta[v_\beta^{m_\beta}].
\end{aligned}
\end{equation}
On each quadric, $[v]\mapsto[v^m]$ is a closed embedding. Indeed, for an
isotropic class $v$ on a symplectic factor of dimension $2m$, polarization
of Fujiki's relation \cite{ref23} gives
$$
\int v^m y^m=c\,q(v,y)^m,\qquad c\ne0.
$$
For $v\ne0$ the right-hand side is a nonzero polynomial in $y$. The linear
map $z\mapsto(y\mapsto\int zy^m)$ therefore induces a projective map defined
at every $[v^m]$. Its composite with the power map is the Veronese embedding
under the identification given by $q$. In particular the power map separates
points and tangent vectors. Projectivity of the quadric makes it a closed
embedding. The Pl\"ucker and Segre embeddings now give the closed embedding
$\iota$ into the indicated K\"unneth summand.

Near $b$, $\iota$ sends the periods of the individual factors to
$\Phi(t)$ in \eqref{core:top-period}. The analytic set $\Phi^{-1}(\im\iota)$
thus contains a neighbourhood of $b$ and equals the whole disc by the
identity theorem. We can now recover $W(t)$, the lines $\ell_\alpha(t)$
and the symplectic periods $\mathcal{P}_\beta(t)=[v_\beta(t)]$ on $\Delta$ as
the components of $\iota^{-1}\circ\Phi$.

To see that the torus and symplectic periods stay in their period domains,
pair $[\tau_t]$ with its conjugate. By the K\"unneth formula this nonzero
pairing is, up to a nonzero scalar, the product of the pairings of the top
classes on the factors. For the torus factor we obtain
$V=W(t)\oplus\overline{W(t)}$. For $S_\beta$, Fujiki's relation gives
$q_\beta(v_\beta(t),\bar v_\beta(t))^{m_\beta}\ne0$ for any local generator.
The sign of $q_\beta(v_\beta(t),\bar v_\beta(t))$ is independent of the
generator. Since the pairing is nowhere zero, it has the same positive sign
throughout the disc as at $b$.

If there is a single factor, we take $D=\varnothing$. The factor family is
$f$ itself, with relative top form $\tau$. In the case of at least two
factors, write $d_i=\dim F_i$ and
$V_i=\operatorname{pr}_i^*H^{d_i}(F_i,\C)$. The relative differential on
$f_*\Omega^p_{\mathcal X/\Delta}$ is $\mathcal O_\Delta$-linear and
vanishes over the K\"ahler fibres near $b$. Its target is torsion-free, so
every local section restricts to a closed form on each fibre. As in Li's proof
of \cite[Lemma~5.2]{ref38}, we take the kernel of the fibrewise period map
modulo $V_i$,
$$
\mathcal L_i=\ker\left(f_*\Omega^{d_i}_{\mathcal X/\Delta}
 \longrightarrow (H^{d_i}(\mathcal X_b,\C)/V_i)\otimes\mathcal O_\Delta\right).
$$
Near $b$, the Hodge and K\"unneth decompositions identify $\mathcal L_i$
with the line of top forms from the $i$-th factor. As a torsion-free
rank-one sheaf on the disc, $\mathcal L_i$ is invertible. We again use
$\operatorname{Pic}(\Delta)=0$ to choose a global generator $\Omega_i$.
The Pl\"ucker relations for $\Omega_i$ hold near $b$, hence everywhere.
Moreover
$$
\bigwedge_i\Omega_i=h(t)\tau,\qquad h(b)\ne0,
$$
where $h$ is holomorphic on $\Delta$ because the fibres are compact and
connected. We take $D=h^{-1}(0)$, which is closed discrete and misses $b$.
Over $\Delta^\circ$ the forms $\Omega_i$ are everywhere nonzero and
decomposable. Define
\begin{equation}\label{core:factor-distributions}
G_i=\{v\in T_{\mathcal X/\Delta}:\iota_v\Omega_i=0\},
\qquad E_i=\bigcap_{k\ne i}G_k.
\end{equation}
These distributions give $T_{\mathcal X/\Delta}=\bigoplus_i E_i$ and
$G_i=\bigoplus_{k\ne i}E_k$ over $\Delta^\circ$. Fibrewise closedness of
the $\Omega_i$ makes the kernels $G_i$ involutive, as are their
intersections $E_i$.

For $x_i\in F_i$, denote by $\Gamma_i$ the marked fundamental class of the
complementary slice $\{x_i\}\times\prod_{k\ne i}F_k$. Let
$\Delta_{\mathrm{prod}}\subset\Delta^\circ$ be the open set of parameters
admitting a local product in which $E_i$ is the $i$th tangent summand
and the $G_i$-leaves have class $\Gamma_i$ for each $i$. It contains $b$. If
$t_j\in\Delta_{\mathrm{prod}}$ tends to $s\in\Delta^\circ$, the form
$$
(\sqrt{-1})^{e_i^2}\Omega_{\widehat i}\wedge\overline{\Omega_{\widehat i}},
\qquad
\Omega_{\widehat i}=\bigwedge_{k\ne i}\Omega_k,\quad e_i=n-d_i,
$$
is fibrewise closed and strictly positive on $G_i$ near $\mathcal X_s$. On
a compact subdisc about $s$, \eqref{core:leaf-volume} bounds the volumes of
the leaves of class $\Gamma_i$ over the $t_j$. We can therefore apply
Proposition~\ref{core:product} to obtain a product near $s$. To identify the
leaf classes in this product, take a local section of its $i$-th factor. Its
inverse image is a smooth family of $G_i$-leaves, whose fundamental class in
the marking has the same value $\Gamma_i$ at $s$ as at $t_j$. All
complementary slices of a given fibre are homologous. We have proved that
$s\in\Delta_{\mathrm{prod}}$, so this open set is also closed in the
connected curve $\Delta^\circ$. Since it contains $b$, it equals
$\Delta^\circ$.

We glue the local factor spaces using their description as leaf spaces of the
distributions $G_i$ in \eqref{core:factor-distributions}. On each fibre,
restriction to a slice with the other coordinates fixed is a left inverse to
pullback from that factor. Pullback thus identifies the cohomology local
system of the factor with the constant subsystem having fibre
$\operatorname{pr}_i^*H^*(F_i,\Z)$ at $b$. In particular, the induced
markings on $H^1$ of the torus and on the Beauville--Bogomolov lattice
$H^2$ of each $S_\beta$ are single-valued.

In local product coordinates, $\Omega_i$ has no differentials in the
complementary directions. Relative closedness makes its coefficients constant
along the connected $G_i$-leaves, so $\Omega_i$ descends to a nowhere
vanishing relative top form on the quotient. The product of the descended
period lines equals $\Phi(t)$ in \eqref{core:top-period}. A decomposable tensor
line determines its line in each tensor factor. Comparing with
\eqref{core:period-embedding}, we find that the top period lines are $\det
W(t)$, $\ell_\alpha(t)$ and $[v_\beta(t)^{m_\beta}]$, respectively.
\end{proof}

For the comparison of the factors, assume that each $S_\beta$ in
\eqref{core:initial-product} has Picard number zero. The torus with period
$W(t)$ is $W(t)^*/H_1(T,\Z)$, where we embed $H_1(T,\Z)$ in $W(t)^*$
by sending a cycle $\gamma$ to the functional
$\omega\mapsto\int_\gamma\omega$ on $W(t)$.

To construct the comparison for $S_\beta$, we mark a deformation by an
isometry of its second cohomology lattice with $H^2(S_\beta,\Z)$ equipped
with the Beauville--Bogomolov form. In the moduli space of marked isomorphism
classes we take the component containing $S_\beta$ with the identity
marking. By surjectivity of the period map on this component and local Torelli
\cite[Theorems~4.1 and~5.5]{ref28}, we can choose near each parameter a marked
family with period $\mathcal{P}_\beta(t)$. After shrinking the disc we can equip its
fibres with a smooth family of K\"ahler forms by K\"ahler stability
\cite{ref32}. We call these local families \emph{comparison families},
following \cite[Proposition~2.4]{ref52} and \cite[\S\S2,4]{ref42}.

\begin{proposition}\label{core:comparison}
Over $\Delta^\circ$ the factor deforming $T$ is fibrewise isomorphic, with
its marking, to the torus determined by $W(t)$. Outside a countable subset
of $\Delta^\circ$, each factor deforming $S_\beta$ has Picard number zero
and is isomorphic, with its marking, to its local comparison fibre. At each
remaining parameter, the factor deforming $S_\beta$ is bimeromorphic to its
local comparison fibre.

If one of these labelled factor families extends across $s\in D$ as a proper
holomorphic submersion, with the prescribed identification on a punctured disc
about $s$, the extended fibre is isomorphic to its comparison fibre in the
torus case and bimeromorphic to its comparison fibre in the symplectic case.
\end{proposition}

\begin{proof}
For the family $p:\mathcal Z\to\Delta^\circ$ deforming $T$, the sheaf
$p_*\Omega^1_{\mathcal Z/\Delta^\circ}$ is torsion-free of generic rank
$g=\dim T$, hence locally free of that rank. A local frame restricts on
every fibre to $g$ independent holomorphic forms. Indeed, a nonzero constant
linear combination vanishing on an entire fibre would be divisible by the
local parameter in the direct-image stalk. The forms are closed by
continuation from the product neighbourhood of $b$.

The de Rham classes of the $g$ one-forms and their complex conjugates are
linearly independent. A relation $\alpha+\bar\beta=du$, with
$\alpha,\beta$ in the span of the frame on one fibre, gives
$\partial\bar\partial u=0$. By compactness $u$ is constant, hence
$\alpha=\beta=0$. These classes form a basis of $H^1(\mathcal Z_t,\C)$,
since the underlying differentiable manifold is a real torus of dimension
$2g$. Its cohomology ring is the exterior algebra on $H^1$, so the wedge
of the $g$ holomorphic forms has nonzero class. The canonical bundle is
trivial, and the wedge is consequently nowhere zero. Its period line is $\det
W(t)$, which determines the space of one-form classes by the Pl\"ucker
embedding.

We fix a base point on $\mathcal Z_t$. Integrating the one-forms from this
point, we obtain a local biholomorphism to $W(t)^*/H_1(T,\Z)$. Since
$\mathcal Z_t$ is compact, the integration map is a covering. On fundamental
groups it sends each loop to the integration functional of its marked homology
class in $H_1(T,\Z)$. This map on fundamental groups is surjective, so the
covering has one sheet and induces the prescribed $H^1$-marking.

Suppose now that the factor family extends across a point of $D$. We extend
the flat marking over the disc and use Lemma~\ref{core:trivial-line} to
trivialize the relative canonical bundle. Closedness of the relative one-forms
and equality of their determinant period with $\det W(t)$ extend from the
punctured disc. Integrating on the extended fibre again gives a one-sheeted
covering.

For the family $\mathcal Z\to\Delta^\circ$ deforming $S_\beta$, write
$d=2m=\dim S_\beta$ and $q=q_\beta$. The generic
value of $h^{0,2}(\mathcal Z_t)$ is one, as it is one near $b$. Its
jumping locus is closed discrete. For each nonzero $\lambda$ in the marked
lattice $H^2(S_\beta,\Z)/\mathrm{torsion}$, the inverse image
$\mathcal{P}_\beta^{-1}(\lambda^\perp)$ is also discrete, since $\rho(S_\beta)=0$.
The complement $G$ of these sets in $\Delta^\circ$ contains $b$. It is
dense and path connected, since its complement in the disc is at most
countable.

Let $G_{\mathrm{IHS}}\subset G$ consist of the parameters for which
$\mathcal Z_t$ is irreducible holomorphic symplectic and the marked point
lies in the chosen component. This locus is relatively open by local
deformation theory and contains $b$. For $t\in G_{\mathrm{IHS}}$, the
$m$-th power of the symplectic period is the recovered top line. The power
embedding in \eqref{core:period-embedding} therefore identifies that period
with $\mathcal{P}_\beta(t)$. By the definition of $G$, the fibre $\mathcal Z_t$ has
Picard number zero, and global Torelli \cite[Theorem~1.3]{ref28} gives a
marked isomorphism to the comparison fibre.

To prove relative closedness, let $t_j\in G_{\mathrm{IHS}}$ tend to $s\in
G$. We choose a comparison family $\mathcal Y$ on a disc about $s$ and
marked isomorphisms $F_j:\mathcal Z_{t_j}\to\mathcal Y_{t_j}$. Fix smooth
families of K\"ahler forms $\omega_t$ on the target and Gauduchon forms
$\gamma_t$ on the source. Using the source markings $\eta_{Z,t}$ and
target markings $\eta_{Y,t}$ onto the same lattice, we have a smooth real
class
\begin{equation}\label{core:marked-comparison-class}
a(t)=\eta_{Z,t}^{-1}\eta_{Y,t}[\omega_t],
\qquad a(t_j)=[F_j^*\omega_{t_j}].
\end{equation}
The classes $a(t_j)$ are bounded because $a(t)$ varies smoothly, and the
pullbacks $F_j^*\omega_{t_j}$ are closed positive $(1,1)$-forms
representing them. The fibres at $t_j$ are K\"ahler and $h^{0,2}(\mathcal
Z_{t_j})=h^{0,2}(\mathcal Z_s)=1$. Thus Lemma~\ref{core:mass-sequence} gives
$$
\int_{\mathcal Z_{t_j}}F_j^*\omega_{t_j}\wedge\gamma_{t_j}^{d-1}\le C .
$$
In differentiable trivializations over the disc the metrics converge smoothly,
with K\"ahler limit on the target. Since $d\ge2$, we can apply the
compactness theorem \cite[Proposition~3.3]{ref42}. After passing to a
subsequence we obtain a meromorphic map $F:\mathcal
Z_s\dashrightarrow\mathcal Y_s$ and a proper analytic subset
$A\subset\mathcal Z_s$ such that the maps $F_j$ converge to $F$ in
$C^\infty_{\rm loc}$ off $A$.

To determine the degree of the limit, write
$\mu(\eta)=(\sqrt{-1})^{d^2}\eta\wedge\bar\eta$ for the volume form of a nowhere vanishing holomorphic top form $\eta$.
On the source and target we normalize local relative volume forms smoothly in
$t$, obtaining fibrewise holomorphic forms $\xi_t,\theta_t$ with
$\int\mu(\xi_t)=\int\mu(\theta_t)=1$. Since each $F_j$ is an isomorphism
of compact connected manifolds, we have
\begin{equation}\label{core:comparison-volume}
F_j^*\theta_{t_j}=c_j\xi_{t_j},\qquad |c_j|=1.
\end{equation}
Pass to a subsequence on which $c_j\to c\in S^1$. Smooth convergence off
$A$ in \eqref{core:comparison-volume} gives $F^*\theta_s=c\,\xi_s$ on
$\mathcal Z_s\setminus A$. In particular $F$ is dominant. On a resolution
of its graph
$\mathcal Z_s\xleftarrow{a}\Gamma\xrightarrow{p}\mathcal Y_s$,
holomorphic continuation gives $p^*\theta_s=c\,a^*\xi_s$. Since $|c|=1$
and $a$ is a modification,
\begin{equation}\label{core:comparison-degree}
\deg F=\int_\Gamma p^*\mu(\theta_s)
      =\int_\Gamma a^*\mu(\xi_s)=1 .
\end{equation}

For $s\in G$, a curve on $\mathcal Y_s$ would give by integration a
rational functional on $H^2(\mathcal Y_s,\Q)$ positive on a K\"ahler class
and zero on $H^{2,0}\oplus H^{0,2}$. Its $q$-dual would be a nonzero
rational $(1,1)$-class, contrary to $\rho(\mathcal Y_s)=0$. We use the
absence of curves to descend the map from a resolution of $F$ by blowups
with smooth centres, as in \cite[proof of Proposition~2.6]{ref52}. Any two
distinct points in a fibre of the last blowup lie on a projective line, so the
map to $\mathcal Y_s$ is constant on that fibre. By properness and normality
we can descend it through this blowup. Repeating the argument gives a
holomorphic map $F$. Its Jacobian is a nonzero section of a trivial line
bundle on the compact connected source and vanishes nowhere. The local
biholomorphism $F$ has degree one by \eqref{core:comparison-degree}.

The biholomorphism makes $\mathcal Z_s$ irreducible holomorphic symplectic.
Its small deformations, with their source markings, give a continuous map from
a connected neighbourhood of $s$ to the marked moduli space
\cite[Proposition~4.3]{ref28}. The image meets the chosen component at the
marked points over $t_j$, so it lies in that component. In particular $s\in
G_{\mathrm{IHS}}$. Relative closedness and connectedness of $G$ give
$G_{\mathrm{IHS}}=G$, and Torelli gives marked isomorphisms throughout
$G$.

It remains to compare the fibres for $s\in\Delta^\circ\setminus G$ and for
$s\in D$ across which the factor family extends. In the latter case we first
extend the marking by parallel transport in the local system of the extended
submersion. In either case we have the smooth class $a(t)$ of
\eqref{core:marked-comparison-class} on a disc about $s$. For each $t\in
G$ in the disc we can choose a marked isomorphism $F_t:\mathcal
Z_t\to\mathcal Y_t$. Its pullback $F_t^*\omega_t$ is a K\"ahler form
representing $a(t)$, so Lemma~\ref{core:mass-dense} bounds $\int_{\mathcal
Z_t}F_t^*\omega_t\wedge\gamma_t^{d-1}$ uniformly for such $t$ on a smaller
disc.

Choose a sequence in $G$ tending to $s$. If $s\in D$,
Lemma~\ref{core:trivial-line} supplies the nowhere vanishing relative top form
on the extended source family. We can now apply the compactness theorem to
this sequence and compute the degree of the limit as in
\eqref{core:comparison-degree}. We obtain a bimeromorphic map $\mathcal
Z_s\dashrightarrow\mathcal Y_s$. Taking the union of the exceptional sets for
the finitely many $S_\beta$ still excludes at most countably many
parameters.
\end{proof}

\subsection{Integral polarizations on the Calabi--Yau factors}\label{core:sec-polarizations}

\begin{lemma}\label{core:integral-kahler}
Let $Y$ be a compact K\"ahler manifold with $h^{2,0}(Y)=0$. Its K\"ahler
cone contains rational classes. For each such class $u$, some positive
multiple of $u$ is the real first Chern class of an ample line bundle. In
particular, $Y$ is projective.
\end{lemma}

\begin{proof}
By Hodge decomposition we have $H^2(Y,\R)=H^{1,1}(Y,\R)$. The K\"ahler cone
is open in this space and hence meets $H^2(Y,\Q)$. For any rational class
$u$ in the cone we can choose an integer $k>0$ such that $ku$ lifts to
an integral class. Since $H^2(Y,\mathcal O_Y)=0$, the exponential sequence
realizes this lift as $c_1(L)$. By the $\partial\bar\partial$-lemma we can
give $L$ a Hermitian metric whose Chern form is a K\"ahler representative of
$ku$. Kodaira's embedding theorem makes $L$ ample.
\end{proof}

\begin{proposition}\label{core:polarization}
Let $g:\mathcal Q\to C$ be a proper holomorphic submersion with connected
fibres over a connected open Riemann surface. Suppose that $\mathcal Q_b$ is
strict Calabi--Yau and carries an ample line bundle $A$ whose Chern class
extends to a flat integral section $\lambda\in H^0(C,R^2g_*\Z)$. Then $C$
has an open subset $U$ containing $b$, with at most countable complement,
such that $\lambda_t$ is the first Chern class of an ample line bundle on
each $\mathcal Q_t$, $t\in U$. If all the fibres have trivial canonical
bundle, $U$ can be chosen so that each fibre over $U$ is strict
Calabi--Yau.
\end{proposition}

\begin{proof}
By the definition of a strict Calabi--Yau manifold in
\S\ref{sec:introduction}, $\mathcal Q_b$ has dimension at least three and no
holomorphic forms of intermediate degree. Hodge symmetry therefore gives
$H^1(\mathcal Q_b,\mathcal O_{\mathcal Q_b})=H^2(\mathcal Q_b,\mathcal
O_{\mathcal Q_b})=0$. The open set
$$
C'=\{t\in C:H^2(\mathcal Q_t,\mathcal O_{\mathcal Q_t})=0\}
$$
contains $b$, and its complement is closed discrete by the analytic
jumping-locus theorem. For $g':\mathcal Q'=g^{-1}(C')\to C'$, Grauert's
theorem gives $R^2g'_*\mathcal O_{\mathcal Q'}=0$. Since $C'$ is Stein,
the Leray spectral sequence and Cartan's theorem B give $H^2(\mathcal
Q',\mathcal O_{\mathcal Q'})=0$.

To realize the marked class on $\mathcal Q'$, consider the integral Leray spectral sequence
$$
 E_2^{p,q}=H^p(C',R^qg'_*\Z)\ \Longrightarrow\ H^{p+q}(\mathcal Q',\Z).
$$
Each $R^qg'_*\Z$ is a local system, and since $C'$ has the homotopy
type of a one-dimensional CW complex, the columns with $p\ge2$ vanish.
No differential can enter or leave $E_2^{0,2}$, so
$E_\infty^{0,2}=H^0(C',R^2g'_*\Z)$. Moreover $R^1g'_*\Z=0$, because
the fibres are diffeomorphic to the simply connected $\mathcal Q_b$.
The edge map is therefore an isomorphism
\begin{equation}\label{core:leray-restriction}
 H^2(\mathcal Q',\Z)\longrightarrow H^0(C',R^2g'_*\Z).
\end{equation}
Under \eqref{core:leray-restriction}, $\lambda|_{C'}$ has a unique
preimage $c\in H^2(\mathcal Q',\Z)$. Since
$H^2(\mathcal Q',\mathcal O_{\mathcal Q'})$ vanishes, the exponential
sequence produces a holomorphic line bundle $L$ with $c_1(L)=c$.
On the fibre at $b$ we have $c_1(L_b)=\lambda_b=c_1(A)$, and because
$H^1(\mathcal Q_b,\mathcal O_{\mathcal Q_b})=0$, the Chern class map on
that fibre is injective; hence every such choice of $L$ gives
$L_b\simeq A$.

To find the fibres on which $L_t$ is ample, we use the first-jet argument of
Rao, Li, K.~Wang and M.~Wang \cite[proof of Corollary~A.5, Step~(II)]{ref56},
following Grothendieck \cite[Th\'eor\`eme~2.1]{groth-analytic}. Choose $m$
large enough that $L_b^m$ is very ample and has no higher cohomology. By
cohomology and base change, the fibre of $g'_*L^m$ at $b$ is
$H^0(\mathcal Q_b,L_b^m)$. Cartan's theorem B on $C'$ allows us to lift a
basis to global sections of $g'_*L^m$. Viewed as sections $s_0,\ldots,s_N$
of $L^m$ on $\mathcal Q'$, their relative first jets generate the jet
bundle along $\mathcal Q_b$ by very ampleness.

We take the minors of the evaluation matrix in $J^1_{\mathcal Q'/C'}(L^m)$
to define the locus where the first jets fail to generate. Properness of
$g'$ makes its image $D_{\mathrm{jet}}$ closed analytic in $C'$. Since
$b$ lies outside this image, $D_{\mathrm{jet}}$ is discrete.

Over $U=C'\setminus D_{\mathrm{jet}}$, the sections induce on each fibre a
holomorphic immersion into $\PP^N$ with $L_t^m$ the pullback of $\mathcal
O(1)$. The pullback of the Fubini--Study form is strictly positive, so
$L_t$ is ample. The complement of $U$ in $C$ is $(C\setminus C')\cup
D_{\mathrm{jet}}$, which is at most countable. If the canonical bundles are
trivial, we further omit the jumping loci of $h^0(\mathcal
Q_t,\Omega_{\mathcal Q_t}^p)$ for $0<p<\dim\mathcal Q_b$. Each is closed
discrete and avoids $b$. The remaining fibres are projective. They are also
simply connected by differentiable local triviality of $g$, hence strict
Calabi--Yau.
\end{proof}

Apply Lemma~\ref{core:integral-kahler} to a strict Calabi--Yau factor
$C_\alpha$ of \eqref{core:initial-product} and fix an integral polarization.
The marking in Proposition~\ref{core:periods} identifies the cohomology of its
deformations with a constant K\"unneth summand on $\Delta^\circ$. The
resulting flat integral class is defined on all of $\Delta^\circ$, so
Proposition~\ref{core:polarization} applies there. If the factor family
extends across $s\in D$, every sufficiently small disc about $s$ contains
uncountably many projective fibres. Rao's theorem \cite[Theorem~1.5]{ref56}
applied to the extended family shows that its fibre over $s$ is Moishezon.

\section{Extension and propagation}\label{core:sec-extension}

\subsection{Extension of the product over a disc}

In proving Theorem~\ref{thm:one-fibre}, we start with the product
of Proposition~\ref{core:periods}, which is defined outside a discrete
set in the disc. To recover a factor at an omitted parameter, we extend the
projection onto its tangent bundle. We
estimate this projection on the nearby K\"ahler fibres and use its
kernel to recover the factor as a leaf space.

\begin{proposition}\label{core:disc}
Let $f:\mathcal X\to\Delta$ be a proper holomorphic submersion with
connected fibres. Suppose that $\mathcal X_b$ has the decomposition
\eqref{core:initial-product}, with $\rho(S_\beta)=0$ for every
symplectic factor. Then every fibre admits a product decomposition
$$
  \mathcal X_t\simeq T_t\times\prod_\alpha C_{\alpha,t}
                     \times\prod_\beta S_{\beta,t}.
$$
Here $T_t$ is a torus of dimension $\dim T$. Each $C_{\alpha,t}$
is Moishezon of dimension $\dim C_\alpha$ and has trivial canonical
bundle. Each $S_{\beta,t}$ is bimeromorphic to an irreducible
holomorphic symplectic manifold of the deformation type of $S_\beta$.
In particular, $\mathcal X_t$ belongs to $\cC$ and has trivial
canonical bundle.

There is a subset $U\subset\Delta$ containing $b$, with at most
countable complement, on which the labelled factors are K\"ahler and have
the same types and deformation types as at $b$. The symplectic factors
over $U$ have Picard number zero.
\end{proposition}

\begin{proof}
If the fibres have dimension zero they are points, so we may assume
that their dimension $n$ is positive. By
Proposition~\ref{core:periods} we have the labelled factor families
over $\Delta^\circ=\Delta\setminus D$, where $D$ is closed discrete
and $b\notin D$. Each factor has a single-valued cohomology marking
and each of its fibres has trivial canonical bundle.
Proposition~\ref{core:comparison} identifies the tori and, off a
countable set, the marked symplectic factors with their comparison
fibres of Picard number zero. Lemma~\ref{core:integral-kahler} supplies
an integral ample class on each $C_\alpha$, and the marking extends
it as a flat section over $\Delta^\circ$; by
Proposition~\ref{core:polarization}, outside a countable set the fibre
is strict Calabi--Yau and the value of the section is ample.

Intersecting these loci for the finitely many Calabi--Yau and
symplectic factors, we obtain a set $U\subset\Delta^\circ$ containing
$b$. Its complement in $\Delta$ is at most countable, so for each
$t\in U$ we can join $b$ to $t$ by a path in $U$. Near each point of
this path the labelled families are deformations through tori, strict
Calabi--Yau manifolds or irreducible holomorphic symplectic manifolds,
respectively \cite[Lemma~4.1]{ref38}. A finite chain of these
neighbourhoods gives the asserted deformation equivalence.

Fix $s\in D$ and take a coordinate disc $V$ with $t(s)=0$
and $V\cap D=\{s\}$. Write $F_i$ for the positive-dimensional
factors at $b$ and $d_i$ for their dimensions. After shrinking
$V$, we can choose a smooth family of K\"ahler forms on the fibres
of each torus or symplectic comparison family. We take
$a_i(t)\in H^2(F_i,\R)$ to be the marked class of this form for a
torus or symplectic factor, and the fixed ample class for a
Calabi--Yau factor. These classes vary smoothly on $V$. For their
sum $a_0(t)$ under the fixed K\"unneth inclusions, we have
\begin{equation}\label{core:factor-volume}
 v(t):=\langle a_0(t)^n,[\mathcal X_t]\rangle
 =\frac{n!}{\prod_i d_i!}\prod_i\langle a_i(t)^{d_i},[F_i]\rangle .
\end{equation}
We can compute \eqref{core:factor-volume} in the marked ring even at
$s$. Each term in the product is the volume of a comparison fibre
or the top self-intersection of an initial polarization. In particular
$v(t)>0$ throughout $V$, and we can normalize the sum by putting
$a(t)=v(t)^{-1/n}a_0(t)$. This class has top self-intersection one. For $t\in U\cap V$, the marked factor
isomorphisms and the polarizations make $v(t)^{-1/n}a_i(t)$ K\"ahler
on each factor. The sum of the pullbacks of their Ricci-flat
representatives is the Ricci-flat form $\omega_t\in a(t)$, by
uniqueness in Yau's theorem \cite{ref68}.

Li removes poles of relative holomorphic forms by estimating the mass
of a Ricci-flat form \cite[\S5.3]{ref38}. We apply the same estimate to
$\omega_t$ to extend the projections $P_i$ from $V\setminus\{s\}$
across $s$. On a product with several factors, $P_i$ is the projection
onto $E_i$ along $G_i$ in \eqref{core:factor-distributions}. These projections are orthogonal
for the product metric $\omega_t$ whenever $t\in U\cap V$. To
estimate their norms we fix a smooth family of Gauduchon metrics $h_t$
over $V$, choose a nowhere vanishing relative volume form $\tau$ as
in Lemma~\ref{core:trivial-line} and put
$\nu_t=(\sqrt{-1})^{n^2}\tau_t\wedge\bar\tau_t$.
For $t\in U\cap V$, Ricci-flatness makes
$\log(\omega_t^n/\nu_t)$ pluriharmonic, hence constant on the compact
connected fibre; the normalization $\int_{\mathcal X_t}\omega_t^n=1$
now gives
$$
 \det_{h_t}\omega_t=\frac{\omega_t^n}{h_t^n}
 =\frac{\nu_t/h_t^n}{\int_{\mathcal X_t}\nu_t}.
$$
The last expression is a smooth positive function on the whole family
over $V$, including $\mathcal X_s$, and its minimum over a compact
subdisc gives a common lower bound $c>0$ for these determinants.

If $\lambda_1\le\cdots\le\lambda_n$ are the eigenvalues of $\omega_t$
relative to $h_t$, then
$\lambda_1|P_iv|_{h_t}^2\le |P_iv|_{\omega_t}^2
\le |v|_{\omega_t}^2\le\lambda_n|v|_{h_t}^2$. Using
$\det_{h_t}\omega_t\le\lambda_1\lambda_n^{n-1}$, we find
\begin{equation}\label{core:projection-trace}
 \|P_i\|_{h_t,\mathrm{op}}^{2/n}
 \le(\lambda_n/\lambda_1)^{1/n}
 \le\frac{\tr_{h_t}\omega_t}{(\det_{h_t}\omega_t)^{1/n}}
 \le c^{-1/n}\tr_{h_t}\omega_t .
\end{equation}
On $U\cap V$ the fibres are K\"ahler and $\omega_t$ is a positive
closed representative of the smooth class $a(t)$. Lemma~\ref{core:mass-dense}
bounds the integral of $\omega_t\wedge h_t^{n-1}$. Integrating
\eqref{core:projection-trace} and using
$(\tr_{h_t}\omega_t)h_t^n=n\omega_t\wedge h_t^{n-1}$, we obtain,
for some $\delta>0$,
\begin{equation}\label{core:projection-integrability}
 \sup_{\substack{t\in U\cap V\\0<|t|<\delta}}
 \int_{\mathcal X_t}\|P_i\|_{h_t,\mathrm{op}}^{2/n}\,h_t^n <\infty .
\end{equation}

In submersion coordinates $(z,t)$ around a point of $\mathcal X_s$
we choose concentric $z$-balls $B'\Subset B$ with $\overline B$ in
the chart. On a smaller base disc $h_t$ is uniformly equivalent to the
coordinate metric on $B$, so each coefficient $u(z,t)$ of $P_i$
satisfies $|u|\le C\|P_i\|_{h_t,\mathrm{op}}$, and Euclidean volume
$dV_z$ is bounded by a constant times $h_t^n$. The function
$|u(\cdot,t)|^{2/n}$ is plurisubharmonic, so the submean inequality and
\eqref{core:projection-integrability} then give
$$
 \sup_{B'}|u(\cdot,t)|^{2/n}
 \le C'\int_B|u(z,t)|^{2/n}\,dV_z\le C''
 \qquad(t\in U\cap V,\ 0<|t|<\delta).
$$
For fixed $z\in B'$, continuity in $t$ carries the bound from
$t\in U$ to every $0<|t|<\delta$. We have therefore bounded
the coefficients of $P_i$ in a punctured neighbourhood of each
point of $\mathcal X_s$. They extend holomorphically across the
fibre, and their extensions agree on overlaps by uniqueness. We
continue to write $P_i$ for the resulting endomorphism. The identities $P_iP_j=\delta_{ij}P_i$,
$\sum_iP_i=1$ and $\tr P_i=d_i$ persist by holomorphic continuation.
The images $E_i$ and kernels $G_i$ are holomorphic subbundles of
constant rank. Their Frobenius tensors vanish on the dense punctured
family and therefore vanish everywhere.

For each $i$, the line bundle $\det E_i^*$ restricts to the pullback
of the trivial factor canonical bundle on every punctured fibre.
By Lemma~\ref{core:trivial-line} we can choose a nowhere vanishing
section $\sigma_i$ of $\det E_i^*$ near $\mathcal X_s$.
Pulling it back under $P_i:T_{\mathcal X/V}\to E_i$, we obtain the
relative form
$$
 \widetilde\Omega_i=(\bigwedge^{d_i}P_i)^*\sigma_i .
$$
On a punctured fibre the pullback of the factor volume form also
trivializes $\bigwedge^{d_i}(T_{\mathcal X/V}/G_i)^*$.
The quotient of the two forms is a nowhere vanishing holomorphic
function on the compact connected fibre, hence a constant.
In particular $\widetilde\Omega_i$ is closed along that fibre.
Holomorphic continuation gives
$d_{\mathcal X/V}\widetilde\Omega_i=0$ on all of $\mathcal X|_V$.

When there is more than one factor, the complementary form
$\Psi_i=\bigwedge_{k\ne i}\widetilde\Omega_k$ has degree $e_i=n-d_i$. The form
$(\sqrt{-1})^{e_i^2}\Psi_i\wedge\bar\Psi_i$ is fibrewise closed and
strictly positive on $G_i=\bigoplus_{k\ne i}E_k$. Choose a sequence
of distinct $t_j\in U\cap V$ tending to $s$. On these fibres every
$G_i$-leaf represents the fixed class of the complementary slice,
so \eqref{core:leaf-volume} bounds their volumes uniformly. We can
now apply Proposition~\ref{core:product} to obtain a product on a
smaller disc about $s$. On the punctured disc each
new projection has the same fibres as the original projection, namely
the $G_i$-leaves. Composing local sections of the new projection with the old one
gives a map from the new target to the old, independent of the
sections because both projections are constant along the same leaves.
Interchanging the projections gives the inverse map. In the single-factor
case the extension is $\mathcal X|_V$ itself.

The labelled factor families now exist near every point of $\Delta$,
and Lemma~\ref{core:trivial-line}, applied to the relative canonical
bundle of each extended family, makes their fibre canonical bundles
trivial. Proposition~\ref{core:comparison} describes the torus and
symplectic factors both over $D$ and over $\Delta^\circ\setminus U$.
In a disc about any parameter $s$ the family deforming $C_\alpha$
has projective fibres at the uncountably many points of $U$ in that
disc, so Rao's theorem \cite[Theorem~1.5]{ref56} makes its fibre at
$s$ Moishezon. All the factors, and hence their product, belong to
$\cC$.
\end{proof}

\subsection{Propagation in the deformation space}\label{core:full-space}

We now remove the Picard-number restriction on the initial product
and allow a base of arbitrary dimension. Let $M$ be the differentiable
manifold underlying \eqref{core:initial-product}. In the space
$\operatorname{Comp}(M)$ of integrable complex structures with its
$C^\infty$ topology, let $\mathscr P$ consist of those structures
for which $M$ is biholomorphic to a product with the prescribed
factor deformation types and with each symplectic factor of Picard
number zero. Membership in $\mathscr P$
depends only on the biholomorphism class, so $\mathscr P$ and its
closure $\overline{\mathscr P}$ are invariant under
$\operatorname{Diff}(M)$. By local Torelli, on each symplectic factor we can choose arbitrarily
small deformations whose periods avoid the hyperplanes orthogonal to
nonzero integral classes. The deformed factors have Picard number zero. Taking their products
with the original torus and Calabi--Yau factors, we see that the
initial product belongs to $\overline{\mathscr P}$.

We first determine the product decomposition at a point
$J\in\overline{\mathscr P}$. The Kuranishi slice theorem gives a continuous
retraction $r:W\to\mathfrak K_J$ of a neighbourhood of $J$ in
$\operatorname{Comp}(M)$ onto a Kuranishi slice. Each $J'\in W$
and $r(J')$ differ by a diffeomorphism isotopic to the identity
\cite[Theorem~3.4 and (3.9)--(3.11)]{ref45}. If
$J\in\overline{\mathscr P}\setminus\mathscr P$, applying $r$ to a sequence in
$\mathscr P$ tending to $J$ gives a sequence in $\mathfrak K_J\cap\mathscr P$
with the same limit. Some irreducible branch of the reduced germ of $\mathfrak K_J$
at $J$ contains a subsequence. We lift these points to a resolution of
the branch. By properness we may pass to a further subsequence converging
to a point $e$ over $J$. The Kuranishi family is a proper smooth
morphism of complex spaces, so its pullback to the resolution is a
proper holomorphic submersion. In a coordinate ball about $e$ we
take the disc cut out by the line through $e$ and one of the lifted
points. The fibre at that point represents a member of $\mathscr P$.
We can therefore apply Proposition~\ref{core:disc} on this disc to
obtain the product decomposition of $Z=(M,J)$ at $e$.
In particular, $Z\in\cC$ and $K_Z\simeq\mathcal O_Z$.
For $J\in\mathscr P$ these conclusions hold by the definition of
$\mathscr P$.

The $\partial\bar\partial$-lemma for $Z\in\cC$ gives
$E_1$-degeneration of the Fr\"olicher spectral sequence of $Z$.
Since $K_Z\simeq\mathcal O_Z$, the generalized Tian--Todorov theorem
gives smoothness of the Kuranishi base at $J$
\cite[Theorem~3.3]{ref1}.

In a small coordinate ball $A\subset\mathfrak K_J$ centred at $J$, we take
$p=J$ if $J\in\mathscr P$. Otherwise the sequence in $\mathfrak K_J\cap\mathscr P$
gives a point $p\in A\cap\mathscr P$. For each $y\in A\setminus\{p\}$,
the complex line through $p$ and $y$ meets $A$ in a disc. By
Proposition~\ref{core:disc}, all but countably many points of this disc
belong to $\mathscr P$. Since the Kuranishi slice sits continuously in
$\operatorname{Comp}(M)$, each such $y$ lies in $\overline{\mathscr P}$.
The retraction now gives a neighbourhood $r^{-1}(A)$ of $J$ entirely
in $\overline{\mathscr P}$, by diffeomorphism invariance. This proves
openness of $\overline{\mathscr P}$ in $\operatorname{Comp}(M)$.

In a proper holomorphic submersion with differentiable fibre $M$, a
local differentiable trivialization identifies the complex structures on
the fibres with a continuous map to $\operatorname{Comp}(M)$.
For a family $g:\mathcal Z\to S$ with this differentiable fibre,
diffeomorphism invariance makes the inverse image independent of the
trivialization. Since $\overline{\mathscr P}$ is open and closed, the locus
\begin{equation}\label{core:deformation-locus}
 \{t\in S:\mathcal Z_t\text{ represents a point of }\overline{\mathscr P}\}
\end{equation}
is open and closed in $S$.

\begin{proof}[Proof of Theorem~\ref{thm:one-fibre}]
We start with the prescribed connected finite \'etale cover
$p_b:\widetilde X_b\to X_b$ and the decomposition \eqref{intro:cover-product} of $\widetilde X_b$.
For $s\ne b$, we join $b$ to $s$ by a smooth embedded arc in
$B$ and take a contractible open tubular neighbourhood $V$ of the
arc. By Ehresmann's theorem we can trivialize $\mathcal X|_V$
differentiably over $V$ and extend $p_b$ to a topological covering
of $\mathcal X|_V$. On the covering space we take the complex
structure pulled back from $\mathcal X|_V$. The covering map is then finite \'etale, and its
composite with $\mathcal X|_V\to V$ has connected fibres. In
particular, the induced map $p_s:\widetilde X_s\to X_s$ has degree
$\deg p_b$.

For $M$ underlying $\widetilde X_b$, the fibre at $b$ represents
a point of $\overline{\mathscr P}$. For the covering family over $V$, the
locus \eqref{core:deformation-locus} is open and closed and contains $b$.
Since $V$ is connected, $\widetilde X_s$ also represents a point
of $\overline{\mathscr P}$. The slice argument gives the required
decomposition of $\widetilde X_s$ and shows that it belongs to
$\cC$. For $s=b$ we take the original cover $p_b$.

To pass to $X_s$, we fix a Hermitian form $h_s$ on it. By the
K\"ahler current characterization of class $\cC$, we can choose a
closed current
$T\ge\varepsilon p_s^*h_s$ on $\widetilde X_s$ for some
$\varepsilon>0$. Its pushforward satisfies
$$
  p_{s*}T\ge\varepsilon p_{s*}p_s^*h_s
          =\varepsilon(\deg p_s)h_s ,
$$
and $X_s\in\cC$.
\end{proof}

\section{The K\"ahler locus}\label{bdy:section}

\subsection{The boundary of the K\"ahler locus}

On a compact complex manifold $X$, we use real Bott--Chern cohomology in
bidegree $(1,1)$, the space of real closed $(1,1)$-forms modulo
$i\partial\bar\partial$ of smooth real functions. For a Hermitian form
$h$ on $X$, a class is nef if, for every $\varepsilon>0$, it has a
smooth representative bounded below by $-\varepsilon h$.

For a K\"ahler modification $\mu:Y\to X$ of a smooth compact manifold
$X\in\cC$ and a real Bott--Chern $(1,1)$-class $\alpha$, we have
\begin{equation*}
 \alpha\text{ is nef}\quad\Longleftrightarrow\quad
 \mu^*\alpha\text{ is nef}.
 \tag{N}\label{bdy:nef-descent}
\end{equation*}
Pullback preserves nefness. The converse is \cite[Lemma~4.5]{ref26},
whose rational-singularity assumption holds for smooth $X$.
On manifolds in $\cC$ we identify Bott--Chern classes with their de Rham images.

\begin{lemma}\label{bdy:hodge-constancy}
In a proper holomorphic submersion whose fibres belong to $\cC$,
the Hodge numbers are locally constant.
\end{lemma}

\begin{proof}
The $\partial\bar\partial$-lemma on each fibre identifies the sum of
the Hodge numbers in degree $k$ with the Betti number $b_k$, which is
locally constant by differentiable local triviality. Near a given
point each summand is at most its value there by upper semicontinuity.
Equality of the sums forces equality for every summand.
\end{proof}

\begin{proof}[Proof of Theorem~\ref{thm:boundary}]
We first find the parameters at which a given modification or a given
curve may fail to extend. In the relative Douady space of
$\mathcal X/B$, the points representing smooth centres form an open
set. Indeed, the universal family of subspaces is flat and proper.
Its nonsmooth locus is closed, and the image of that locus consists
precisely of the parameters with a nonsmooth fibre. Over each smooth
stratum of the open set we blow up the pulled-back family along its
universal centre. Both the ambient family and the centre are smooth
over the stratum, so the blowup is smooth over the stratum and its
fibres are the prescribed blowups.

We obtain towers of arbitrary finite length by making the same
construction on the last family in each tower.
At every step the relative Douady space embeds in the absolute Douady
space of the total space \cite[\S3.3]{ref21}. Fujiki's countability
theorem \cite{ref22} gives a countable base for the latter whenever the
total space has a countable base. Induction on the length of the tower
therefore gives second-countable parameter spaces at every finite
stage, with only countably many smooth strata at each step. We also
use the relative Douady locus of pure one-dimensional subspaces of
$\mathcal X/B$. Its fundamental-cycle map takes values in the
relative space of one-cycles \cite[\S3.3]{ref21}.

We stratify each reduced parameter space by the rank of its projection
to $B$. On its regular part we take the open loci of locally constant
rank and repeat the construction on the remaining analytic subsets.
Their dimensions decrease, so we obtain countably many smooth strata
on each of which the rank is constant. On a stratum of rank
$r<m=\dim_{\C} B$, the constant rank theorem gives a neighbourhood of
each point whose image lies in an embedded $r$-dimensional complex
submanifold of a coordinate neighbourhood in $B$. Second countability
gives a countable subcover of such neighbourhoods. Let $E_0$ be the
union of the resulting submanifold patches over all these strata and
all tower lengths. If $s\notin E_0$, every parameter point representing
a tower or an irreducible curve in $X_s$ lies on a stratum
submersive over $B$. A local holomorphic section through that point
extends the tower or the fundamental cycle over a neighbourhood of $s$.

Let $s\notin E_0$ and suppose that $X_s\in\cC$. There is a finite
tower of blowups of $X_s$ with smooth centres whose last space is
K\"ahler \cite[proof of Theorem~3.4]{ref19}. Since $s\notin E_0$, we
can extend the chosen tower over a coordinate ball about $s$. After
shrinking to a smaller ball $U$, we have a modification
$\mu:\mathcal Y_U\to\mathcal X_U$ with all $Y_t$ K\"ahler, by
K\"ahler stability \cite{ref32}. Every $X_t$ over $U$
now belongs to $\cC$. By Lemma~\ref{bdy:hodge-constancy} the Hodge
summands have constant ranks, and \eqref{intro:projected-connection}
defines the projected connection on $\mathcal X_U$ as well as on
$\mathcal Y_U$. Shrink the ball about $s$ once more, if necessary, to
apply the local cone theorem of Demailly and P\u{a}un
\cite[Theorem~0.9 and \S5]{ref19} to $\mathcal Y_U\to U$.

From these balls we choose a countable subcover of the points outside
$E_0$ whose fibres belong to $\cC$. On each chosen ball the cone
theorem gives countably many proper analytic exceptional sets. We
adjoin their smooth strata to $E_0$ and denote the resulting union
by $E$.

To compare the cones on $X_t$ we use pullback in degree two. Since
$\mu_t$ has degree one, $\mu_t^*$ is injective, and by naturality it
commutes with the Gauss--Manin connections. A holomorphic pullback
preserves Hodge type, so $\mu_t^*$ also commutes with the projections
onto the $(1,1)$-summands; by \eqref{intro:projected-connection},
$$
 \nabla^{1,1}_Y(\mu^*\alpha)=\mu^*(\nabla^{1,1}_X\alpha).
$$
Together with \eqref{bdy:nef-descent} this gives
\begin{equation}\label{bdy:nef-intersection}
 \mu_t^*\operatorname{Nef}(X_t)=
 \mu_t^*H^{1,1}(X_t,\R)\cap\operatorname{Nef}(Y_t).
\end{equation}
Along a path in $U\setminus E$ the two connections identify the
pullback subspaces at the endpoints, and the cone theorem identifies the
K\"ahler cones upstairs, hence their closures, the nef cones.
By \eqref{bdy:nef-intersection} and the injectivity of $\mu_t^*$,
parallel transport therefore identifies the nef cones downstairs.

Fix a coordinate ball $U$ and two points of $U\setminus E$. We join
them inside $U$ by a broken line with one intermediate point. For an
endpoint $x\in U\setminus E$ and a submanifold patch $A$ of $E$,
the intermediate points for which the segment from $x$ meets $A$ lie
in
\begin{equation}\label{bdy:path-avoidance}
 \{x+r(a-x):a\in A\cap U,\ r\ge1\}.
\end{equation}
The ray map is smooth and its domain has real dimension at most
$2m-1$, so each image has measure zero, and a countable union of them
still has measure zero. The same argument at the other endpoint
produces an intermediate point in $U$ outside both null sets, and by
convexity the two segments lie in $U\setminus E$.

If $s\in\partial\BK\setminus E$ and $X_s\in\cC$, then $X_s$ is
non-K\"ahler by openness of $\BK$. Since $X_s$ is smooth, the pair
$(X_s,0)$ satisfies the hypotheses of \cite[Corollary~1.4]{ref26}.
There is therefore a rational curve $C\subset X_s$ with
$-[C]\in\overline{\mathrm{NA}}(X_s)$, the closed cone generated by
classes of positive closed currents of bidimension $(1,1)$
\cite[Definition~2.17]{ref26}.
Every nef class is nonnegative on this cone, by the definition of nefness.

Since $s\notin E_0$, the curve $C$ extends to nonzero effective
one-cycles $C_u$ over a ball $V$ about $s$ contained in a ball of
the modification cover. In a differentiable trivialization their
periods against integral cohomology classes are continuous and
integer-valued \cite[\S3.3]{ref21}, so $[C_u]$ is flat in real
homology. By \eqref{bdy:path-avoidance} we can join a point
$t\in(V\cap\BK)\setminus E$ to $s$ in $V\setminus E$.
Along this path a K\"ahler class $\alpha_t$ transports to a nef
class $\alpha_s$ by \eqref{bdy:nef-intersection}.
The Gauss--Manin derivative of the $\nabla^{1,1}$-parallel class
has types $(2,0)+(0,2)$ and pairs to zero with $C_u$. Hence
$$
 0<\int_{C_t}\alpha_t=\int_C\alpha_s\le 0,
$$
where the last inequality follows from $-[C]\in\overline{\mathrm{NA}}(X_s)$.

If all fibres belong to $\cC$, we have just proved
$\partial\BK\subset E$. Since $\BK$ is open, its intersection
with $B\setminus E$ is both open and closed in $B\setminus E$.
The complement $B\setminus E$
is path connected. Indeed, connect any two of its points by a chain of
coordinate balls with successive overlaps. Each overlap contains a point
outside $E$, and the construction in \eqref{bdy:path-avoidance}
joins successive points by a path in the corresponding ball. If $\BK\ne\varnothing$,
its openness and the fact that $E$ has measure zero give
$\BK\cap(B\setminus E)\ne\varnothing$. Hence
$B\setminus E\subset\BK$. This complement is dense because $E$
has measure zero. Each patch has Hausdorff dimension
at most $2m-2$, and so does their countable union. For $m=1$,
the union is at most countable.

Subdivide a piecewise smooth path in $B\setminus E$ into arcs lying
in balls of the modification cover. On each arc, $\nabla^{1,1}$-transport
identifies the nef cones by \eqref{bdy:nef-intersection}. The fibres along the path are now known
to be K\"ahler. Taking interiors gives \eqref{intro:cone-identification}
on each arc, and composition gives the equality on the whole path.
\end{proof}

\begin{remark}
The dimension bound in Theorem~\ref{thm:boundary} is attained by pulling
Hironaka's family back under the projection $\Delta^m\to\Delta$
onto the first factor. The central threefold of Hironaka's family
is Moishezon and non-K\"ahler, and the other fibres are projective
\cite{ref27,ref6}. The non-K\"ahler locus of the pullback is
$\{0\}\times\Delta^{m-1}$.
\end{remark}

\subsection{The irreducible holomorphic symplectic case}\label{sec:symplectic-periods}

\begin{corollary}\label{cor:no-curves}
If $f$ has an irreducible holomorphic symplectic fibre, any fibre
$X_s$ bimeromorphic to an irreducible holomorphic symplectic
manifold $Y$ without rational curves is biholomorphic to $Y$.
In particular, if $Y$ has Picard number zero, then $X_s\simeq Y$.
\end{corollary}

\begin{proof}
The one-factor case of \S\ref{core:full-space} gives
$K_{X_s}\simeq\mathcal O_{X_s}$. A sequence of blowups with smooth
centres resolves a bimeromorphic map $X_s\dashrightarrow Y$.
Since $Y$ contains no rational curves, the resolved map to $Y$
is constant on the projective-space fibres of the last blowup.
We can therefore descend the map through the last blowup. Repeating
in reverse order, we obtain a bimeromorphic holomorphic map
$g:X_s\to Y$. The Jacobian of $g$ is a nonzero section
of the trivial bundle
$K_{X_s}\otimes g^*K_Y^{-1}$. It vanishes nowhere, so $g$ is a
local biholomorphism of degree one. If $Y$ has Picard number
zero, the curve-class argument of Proposition~\ref{core:comparison}
shows that $Y$ contains no curves.
\end{proof}

In Theorem~\ref{cor:period-quotient}, $\mathcal T_0$ carries the
quotient topology induced by the $C^\infty$ topology on
$\operatorname{Comp}(M)$. For the Beauville--Bogomolov form $q$ on
$H^2(M,\Z)$, the marked period domain is
\begin{equation}\label{bdy:period-domain}
 \mathcal D_M=\{[\sigma]\in\PP H^2(M,\C):
     q(\sigma,\sigma)=0,\quad q(\sigma,\bar\sigma)>0\}.
\end{equation}
A period $[\sigma]$ has Picard number zero if
$\sigma^\perp\cap H^2(M,\Q)=0$. For cohomologically marked
manifolds, Perego studied inseparability in the closure of a component
of the hyperk\"ahler moduli space \cite[Proposition~2.4]{ref52}.

\begin{proof}[Proof of Theorem~\ref{cor:period-quotient}]
By \S\ref{core:full-space}, each $X\in\mathcal T_0$ belongs to
$\cC$, has trivial canonical bundle and is bimeromorphic to an
irreducible holomorphic symplectic manifold. The symplectic form on
the bimeromorphic model induces a closed generator $\sigma$ of
$H^0(X,\Omega_X^2)$ by bimeromorphic invariance of holomorphic
forms. For $\dim_\C X=2m$, the form $\sigma^m$ is nonzero on
the common open set, hence nowhere zero since $K_X$ is trivial.
Moreover, $X\in\cC$ gives the $\partial\bar\partial$-lemma.

The Fujiki relation $\int_M x^{2m}=c_M q(x,x)^m$ for the given
hyperk\"ahler structure is an identity on $H^2(M,\C)$
\cite{ref23}. For $x=[\sigma]$ we have $q(\sigma,\sigma)=0$
by type. If instead we take $x=[\sigma+\bar\sigma]$, we obtain a nonzero multiple of
$q(\sigma,\bar\sigma)^m$ on the right and a nonzero multiple of
$\int_M\sigma^m\wedge\bar\sigma^m$ on the left. The latter integral
is nonzero because $\sigma^m$ is a volume form.

On each Kuranishi slice the spaces $H^0(X,\Omega_X^2)$ have
dimension one, so Grauert's theorem gives a local holomorphic frame
for the line of two-forms. Its de Rham class varies continuously in
the marking. A change of frame multiplies $q(\sigma,\bar\sigma)$
by the squared modulus of a nowhere vanishing function, and
$\operatorname{Diff}^0(M)$ acts trivially on cohomology. The sign
is consequently locally constant on $\mathcal T_0$ and positive
at the initial structure. Connectedness gives the positivity in
\eqref{bdy:period-domain} on the whole component.

By local Torelli \cite[Theorem~4.6 and Corollary~4.7]{ref1}, the
restriction of $\mathcal{P}$ to a small Kuranishi slice is an immersion. Since the slice
has dimension $b_2(M)-2=\dim\mathcal D_M$, we can use the periods
as local coordinates. To obtain a chart in the quotient topology, we
take the local retraction $r$ onto the slice in Meersseman's product
chart \cite[Theorem~3.4, (3.8)--(3.10)]{ref45}.
For each open subset $V$ of the slice, $r^{-1}(V)$ is open and
has the same $\operatorname{Diff}^0(M)$-saturation as $V$.
The saturation is open, being a union of translates of $r^{-1}(V)$.
Equivalent points of the slice have the same period and hence coincide
in the local period coordinates.
After shrinking the slice, period coordinates identify a neighbourhood
$W\subset\mathcal T_0$, with the quotient topology, with a coordinate
ball $\Omega\subset\mathcal D_M$.

By \S\ref{core:full-space}, $W$ contains a K\"ahler point and all
fibres of the family on the corresponding slice belong to $\cC$.
By Theorem~\ref{thm:boundary}, the non-K\"ahler parameters in $\Omega$
lie in a countable union $E$ of complex submanifold patches of
positive codimension. The K\"ahler parameters form an open subset of $\Omega$
containing the dense, path-connected set $\Omega\setminus E$.
Every K\"ahler parameter can be joined to this set inside a small ball
of K\"ahler parameters. Hence $W\cap\mathcal T_{0,\mathrm K}$ is dense
and path connected in $W$. Two overlapping period charts have a
K\"ahler point in their intersection, so their K\"ahler loci belong
to the same connected component. Since $\mathcal T_0$ is connected,
these local loci all belong to the hyperk\"ahler Teichm\"uller component
of the initial structure and exhaust $\mathcal T_{0,\mathrm K}$.

By global Torelli \cite{verbitsky-torelli}, in the formulation of
Looijenga \cite[Remark~2.6 and Theorem~3.1]{looijenga-teich},
$\mathcal{P}(\mathcal T_{0,\mathrm K})=\mathcal D_M$, and points in
$\mathcal T_{0,\mathrm K}$ with the same
period are inseparable. Now let $X,X'\in\mathcal T_0$ have the same period. Inside any
given neighbourhoods of $X$ and $X'$ we can choose charts over
a common ball about that period. Each chart contains a K\"ahler locus
whose image is open and dense in the ball. Choose a period in the
intersection of the two images. The two corresponding K\"ahler points
are inseparable by global Torelli, so the chosen neighbourhoods meet. Points
with distinct periods have disjoint neighbourhoods because
$\mathcal D_M$ is Hausdorff. On both $\mathcal T_{0,\mathrm K}$ and $\mathcal T_0$ the
fibres of $\mathcal{P}$ are therefore precisely the inseparability
classes.

For $S=\mathcal T_{0,\mathrm K}$ or $S=\mathcal T_0$, a continuous map
$h$ from $S$ to a Hausdorff space is constant on inseparable points.
Since $\mathcal{P}(S)=\mathcal D_M$, it factors uniquely as $h=\bar h\circ\mathcal{P}|_S$.
For an open set $O$ in the target of $h$ the preimage
$\bar h^{-1}(O)=\mathcal{P}(h^{-1}(O))$ is open, because $\mathcal{P}|_S$ is open in
period coordinates. This is the universal property of both quotients in
\eqref{bdy:hausdorff-quotient}, whose complex structures come from the
same period charts.

To compare $X\in\mathcal T_0$ with a K\"ahler point
$Y\in \mathcal T_{0,\mathrm K}$ of the same period, take shrinking
neighbourhoods of $X$ and $Y$ in their period charts. By
inseparability we can choose a point in each intersection and
represent it on the two slices by $X_j\to X$ and $Y_j\to Y$. Since $X_j$
and $Y_j$ represent the same point
of $\mathcal T_0$, there are biholomorphisms $F_j:X_j\to Y_j$
isotopic to the identity on $M$. On a small K\"ahler neighbourhood
of $Y$, a smooth family of fibrewise K\"ahler forms gives smoothly
convergent forms $\omega_j$ with K\"ahler limit. In the fixed
marking, $[F_j^*\omega_j]=[\omega_j]$ because $F_j$ is isotopic
to the identity, so the pullback classes are bounded. The
$\partial\bar\partial$-lemma on $X$ implies that $X$ is strongly
Gauduchon, meaning that $X$ admits a real closed $(2d-2)$-form
with strictly positive $(d-1,d-1)$-component, where
$d=\dim_\C X$ \cite[Lemma~3.1(i)]{ref42}. For a smooth family of Hermitian source
metrics, part~(ii) of the same lemma bounds the masses of the positive
forms $F_j^*\omega_j$ in terms of their bounded cohomology classes. The compactness theorem
\cite[Proposition~3.3]{ref42} gives a meromorphic map
$F:X\dashrightarrow Y$ and a proper analytic subset $A\subset X$
such that a subsequence of $F_j$ converges to $F$ smoothly on
compact subsets of $X\setminus A$.

To compute the degree of $F$, normalize the local fibrewise
holomorphic volume forms $\xi_j$ on $X_j$ and $\theta_j$ on
$Y_j$ to have unit volume. As in
\eqref{core:comparison-volume} this gives $F_j^*\theta_j=c_j\xi_j$
with $|c_j|=1$; passing to a further subsequence, $c_j\to c\in S^1$.
On $X\setminus A$ smooth convergence gives $F^*\theta=c\xi$, and
since the limiting form is nowhere zero, $F$ is dominant. Integration
on a resolution of the graph as in \eqref{core:comparison-degree} gives
$\deg F=1$, so $X$ is bimeromorphic to $Y$. Since every period has
a K\"ahler representative $Y$, any two points of $\mathcal T_0$ with
that period are bimeromorphic to the same $Y$. At a period of Picard
number zero, Corollary~\ref{cor:no-curves} gives $X\simeq Y$.
\end{proof}

\section{The ample locus of an integral class}\label{sec:ample}

\subsection{Ample classes and the non-K\"ahler locus}

To find the non-K\"ahler locus in Theorem~\ref{thm:ample}, we fix an
integral class and determine where it has an ample representative.
For a line bundle on the total space, we can test powers of the
bundle on length-two subspaces of the fibres. This gives the Zariski
openness of the ample locus used by Koll\'ar in the proof of
\cite[Proposition~19]{kollar-ample}. Here Zariski open means the
complement of a closed analytic subset.

\begin{lemma}\label{ample:line-bundle}
Let $g:Y\to S$ be a proper holomorphic submersion with connected
positive-dimensional fibres, and let $L$ be a holomorphic line
bundle on $Y$. The locus $\operatorname{Amp}(L)$ of points
$s\in S$ for which $L_s=L|_{Y_s}$ is ample is Zariski open.
\end{lemma}

\begin{proof}
Let $p:\mathscr D\to S$ be the relative Douady space of length-two
subspaces in the fibres. To see that $p$ is proper, we blow up
$Y\times_S Y$ along the relative diagonal. The blowup maps onto
$\mathscr D$. Off the diagonal, the map sends
an ordered pair to the union of its two points. A point of the
exceptional divisor specifies the tangent direction of a nonreduced length-two
subspace. In relative coordinates the map is the usual one to
the Hilbert square \cite[\S1]{totaro-square}. Since the blowup is
proper over $S$, so is $\mathscr D$.

Write $q:Y\times_S \mathscr D\to \mathscr D$ for the projection and $\mathcal I$
for the universal ideal. The universal length-two family and
$Y\times_S \mathscr D$ are flat over $\mathscr D$, so the universal ideal is flat
over $\mathscr D$ as well. For each $k\ge1$, upper semicontinuity for the
proper map $q$ gives the closed analytic subset
$$
 \mathscr D_k=\{\xi\in \mathscr D:
 H^1(Y_{p(\xi)},L_{p(\xi)}^{\,k}\otimes I_\xi)\ne0\}.
$$
By Remmert's theorem, $p(\mathscr D_k)$ is closed analytic in $S$.
If $s\notin p(\mathscr D_k)$, the restriction sequence for any length-two
subspace $\xi\subset Y_s$ gives a surjection
\begin{equation}\label{ample:length-two-restriction}
 H^0(Y_s,L_s^k)\longrightarrow H^0(\xi,L_s^k|_\xi).
\end{equation}
Taking $\xi$ first to be a pair of distinct points and then a
double point in a prescribed tangent direction, we see that sections
of $L_s^k$ separate points and tangent directions. Hence $L_s^k$
is very ample. Conversely, if $L_s$ is ample, we can choose $k$
large enough that $L_s^k$ is very ample and $H^1(Y_s,L_s^k)=0$.
For this one $k$, very ampleness gives surjectivity in
\eqref{ample:length-two-restriction} for every $\xi$.
Since $H^1(Y_s,L_s^k)=0$, the restriction sequence identifies the
cokernel with $H^1(Y_s,L_s^k\otimes I_\xi)$. We have proved that
$s\notin p(\mathscr D_k)$ for some $k$ precisely when $L_s$
is ample. In particular,
\begin{equation}\label{ample:line-bundle-locus}
 \operatorname{Amp}(L)=\bigcup_{k\ge1}(S\setminus p(\mathscr D_k)).
\end{equation}
Each set on the right is Zariski open.
\end{proof}

\begin{proof}[Proof of the first assertion of Theorem~\ref{thm:ample}]
If the fibres of \eqref{intro:family} have dimension zero, each fibre
is a point and we take $F=\varnothing$. Assume henceforth that the
fibre dimension is positive. By Lemma~\ref{bdy:hodge-constancy},
the Hodge numbers are constant on the connected base. The vanishing
of $h^{2,0}(X_s)$ at the parameter in the hypothesis gives, by the
Hodge decomposition of the fibres in $\cC$,
\begin{equation}\label{ample:second-cohomology}
 H^2(X_t,\mathcal O_{X_t})=0,\qquad
 H^2(X_t,\R)=H^{1,1}(X_t,\R)
 \quad(t\in B).
\end{equation}
At every K\"ahler parameter, \eqref{ample:second-cohomology} makes the
K\"ahler cone open in the full real second cohomology. By
Lemma~\ref{core:integral-kahler}, it contains the first Chern class
of an ample line bundle.

Fix a sufficiently small coordinate polydisc $U\subset B$ and a
section $\lambda\in H^0(U,\Lambda)$. Using a differentiable
trivialization, we can lift $\lambda$ to an integral class on
$\mathcal X_U=f^{-1}(U)$. By the vanishing in
\eqref{ample:second-cohomology}, Grauert's theorem gives
$R^2f_*\mathcal O_{\mathcal X}=0$. Since $U$ is Stein, the Leray
spectral sequence and Cartan's theorem~B yield
$H^2(\mathcal X_U,\mathcal O_{\mathcal X_U})=0$. The exponential
sequence now allows us to choose a holomorphic line bundle $L$ on
$\mathcal X_U$ whose first Chern class is the chosen lift.

Any two line bundles representing $\lambda_t$ have the same real
first Chern class, since their integral classes differ at most by
torsion. If one is ample then $X_t$ is projective, and numerical
equivalence gives ampleness of the other. We may therefore write
$A_\lambda=\operatorname{Amp}(L)$ independently of the chosen
bundle on $\mathcal X_U$. Its complement is closed analytic by
\eqref{ample:line-bundle-locus}.

At a K\"ahler parameter $t\in U$, we take the class of an ample
line bundle on $X_t$ and extend its image in $\Lambda_t$ to the
unique flat section $\lambda$ on $U$ with that value. Then
$t\in A_\lambda$, since ampleness depends only on the class.
Conversely, at every point of $A_\lambda$ the fibre is projective
and hence K\"ahler. Taking complements, we obtain
\begin{equation}\label{ample:nonkahler-locus}
 (B\setminus\BK)\cap U
   =\bigcap_{\lambda\in H^0(U,\Lambda)}(U\setminus A_\lambda).
\end{equation}
At a point $s$ of the intersection in \eqref{ample:nonkahler-locus},
we can choose finitely many of the defining ideals whose sum contains
all the others, since $\mathcal O_{U,s}$ is Noetherian. In a
sufficiently small neighbourhood of $s$, take irreducible
representatives of the branches of the corresponding finite
intersection. Every remaining closed analytic set contains
the germ of each branch, hence the whole representative by the
identity theorem. The full intersection agrees locally with the
finite intersection. Hence $B\setminus\BK$ is closed analytic in $B$
and is proper because the family has a K\"ahler fibre.
\end{proof}

On the universal cover $\pi:\widetilde B\to B$, each flat section
$\lambda$ of $\pi^*\Lambda$ has an ample locus $A_\lambda$.
The local ample loci agree on overlaps by their fibrewise description,
so $Z_\lambda=\widetilde B\setminus A_\lambda$ is closed analytic.

\begin{proposition}\label{ample:descent}
If all fibres belong to $\cC$, $\BK\ne\varnothing$, and $h^{2,0}$
vanishes on some fibre, the following conditions are equivalent.

\smallskip\noindent
(1) There is a countable union $F$ of proper closed analytic subsets
of $B$ containing $B\setminus\BK$ such that full Gauss--Manin
transport identifies the K\"ahler cones along every piecewise smooth
path in $B\setminus F$.

\smallskip\noindent
(2) For every $\lambda$ with $A_\lambda\ne\varnothing$ and every
irreducible component $W$ of $Z_\lambda$, the image $\pi(W)$ is
contained in a proper closed analytic subset of $B$.
\end{proposition}

\begin{proof}
Under (2), for each $W$ we choose such a subset of $B$ and take $F$
to be their union. There are countably many integral classes in the
marking and at most countably many components of each $Z_\lambda$.
Over $\widetilde B\setminus\pi^{-1}(F)$ every class ample somewhere
is ample everywhere. At least one such class exists by
\eqref{ample:second-cohomology} and the existence of a K\"ahler
fibre. Thus $B\setminus F\subset\BK$. In the marking, the rational
points of each of these K\"ahler cones are precisely the positive
rational multiples of the same ample integral classes. They determine
the cones since these are open and convex in the full real second
cohomology. Any path in $B\setminus F$ lifts to the complement of
$\pi^{-1}(F)$, which gives (1).

Conversely, if $F=\bigcup_j F_j$ satisfies (1), then
$\widetilde B\setminus\pi^{-1}(F)$ is dense and any two of its
points can be joined there by a piecewise smooth path, as in
\eqref{bdy:path-avoidance}. For $A_\lambda\ne\varnothing$ this
complement meets $A_\lambda$. By (1), $\lambda$ is K\"ahler at
every point of the complement, hence ample there. Each irreducible
component $W$ of $Z_\lambda$ is therefore covered by the closed
analytic subsets $W\cap\pi^{-1}(F_j)$. By Baire's theorem one of
these subsets has interior in $W$ and hence equals $W$.
For this $j$ we have $\pi(W)\subset F_j$.
\end{proof}

\begin{proof}[Completion of the proof of Theorem~\ref{thm:ample}]
Under finite monodromy each $\lambda$ has finite orbit, so the
translates of $Z_\lambda$ under the deck group form a finite family.
For $A_\lambda\ne\varnothing$ their union is a proper closed analytic
subset of $\widetilde B$. By invariance it descends to a proper closed
analytic subset of $B$ containing $\pi(Z_\lambda)$, as one sees on
evenly covered neighbourhoods. Proposition~\ref{ample:descent} gives
the second assertion.
\end{proof}

When $\dim B=1$, every component $W$ in (2) is a point.
Its image is closed analytic in $B$, so the cone assertion holds
for arbitrary monodromy.

\begin{proof}[Proof of Corollary~\ref{cor:moishezon-seed}]
By stability of the K\"ahler property and upper semicontinuity of
$h^{2,0}$, fibres near $b$ are K\"ahler with $h^{2,0}=0$.
Every such fibre is projective by Lemma~\ref{core:integral-kahler}.
To propagate the Moishezon property, let $V$ be the interior of
the set of Moishezon parameters. Given a coordinate ball $U$
meeting $V$, we fix $v\in U\cap V$. For any
$s\in U\setminus\{v\}$, the complex line through $v$ and $s$
cuts out a disc in $U$. The fibres over a subdisc about $v$ are
Moishezon, so Rao's specialization theorem \cite[Theorem~1.5]{ref56}
applied on the disc gives the same conclusion for $X_s$. We have
proved that every coordinate ball meeting $V$ lies in $V$. Thus
$V$ is both open and closed, and contains $b$, so $V=B$.
Every Moishezon manifold belongs to $\cC$, and we may now apply
Theorem~\ref{thm:ample}.
\end{proof}

\subsection{A family of rational surfaces with infinite monodromy}\label{ample:monodromy}

\begin{proof}[Construction of Example~\ref{ex:monodromy}]
Let $S$ be the rational elliptic surface obtained by blowing up the
nine base points of a general pencil of plane cubics chosen to avoid
reducible members. The elliptic fibration has irreducible fibres, and
$S$ has Picard number ten. By the Shioda--Tate formula its
Mordell--Weil group has rank eight, so there is a section of
infinite order.
It extends to an automorphism of $S$. The zero
section $C$ is a $(-1)$-curve, and the curves $g^nC$ are
pairwise distinct \cite[Corollaries~6.9 and~6.13, \S7.6]{SchuettShioda}.

Consider the family $\operatorname{Bl}_{\mathrm{diag}}(S\times S)
\to S$ given by the first projection, with fibre
$S_p=\operatorname{Bl}_p S$ over $p\in S$. The automorphism
$g\times g$ lifts to the blowup. The product of translation
$z\mapsto z+1$ on $\C$ with the lift generates an action on
$\C\times\operatorname{Bl}_{\mathrm{diag}}(S\times S)$.
The quotient family has base
$$
 B=(\C\times S)/\langle(z,p)\mapsto(z+1,gp)\rangle.
$$
The translation in the first factor makes the action free and properly
discontinuous. Over an evenly covered open subset of $B$, we can
identify the quotient family with the family of blowups over one
sheet. The induced map to $B$ is therefore a proper holomorphic
submersion with projective rational surface fibres.

Let $\pi_p:S_p\to S$ be the blowdown and $E_p$ the exceptional
divisor. Over $\C\times S$ the blowup formula gives the marking
\begin{equation}\label{ample:flat-marking}
 H^2(S,\R)\oplus\R e \xrightarrow{\ \sim\ } H^2(S_p,\R),\qquad
 \alpha+u e\longmapsto\pi_p^*\alpha+u[E_p].
\end{equation}
Classes in the first summand pull back from the second copy of $S$,
and $e$ is represented by the relative exceptional divisor. Thus
the marking is flat, and all classes are of type $(1,1)$ since $S$
is rational. Write $[C]\in H^2(S,\R)$ for the Poincar\'e dual of the
zero section. On the quotient, the monodromy orbit of $[C]$ contains
the classes of the curves $g^nC$, $n\in\Z$. Distinct curves in
this orbit have nonnegative intersection, whereas each has
self-intersection $-1$, so the monodromy on $H^2$ has infinite
image.

To compare the cones for centres on and off $C$, we pair their
classes with $\delta=[C]-e$ in the marking
\eqref{ample:flat-marking}. We use the same symbols for the
corresponding classes on each $S_p$. If $p\in C$, the strict transform of $C$ represents
$\delta$ on $S_p$. Hence $\omega\cdot\delta>0$ for every
$\omega\in\mathcal K(S_p)$. If
$q\notin C$, we can construct a K\"ahler class on $S_q$ with
negative pairing. Contract $C$ to a smooth point $a$ of a
projective surface $S'$, and let $q'$ be the image of $q$.
On $\operatorname{Bl}_{q'}S'$ we choose a K\"ahler class
$\eta-r e_{q'}$, where $\eta$ is pulled back from a K\"ahler class
on $S'$ and $r>0$ is small. Blowing up the distinct point $a$
gives, for sufficiently small $\varepsilon>0$, the K\"ahler
class $\eta-r e_{q'}-\varepsilon[C]$ on $S_q$. Here
$e_{q'}=e$ on $S_q$, and $[C]$ is the exceptional class
over $a$. Since
$[C]^2=e_{q'}^2=-1$, $[C]\cdot e_{q'}=0$, and $\eta$ has zero
intersection with both exceptional classes, we have
\begin{equation}\label{ample:negative-pairing}
 (\eta-r e_{q'}-\varepsilon[C])\cdot\delta=\varepsilon-r<0
\end{equation}
after choosing $0<\varepsilon<r$.

By \eqref{ample:negative-pairing}, the open set
$\{\alpha\in\mathcal K(S_q):\alpha\cdot\delta<0\}$ in $H^2(S_q,\R)$
is nonempty, so it contains a rational class. A positive integral multiple gives
an ample integral class $\lambda$ on $S_q$. In the marking
\eqref{ample:flat-marking} the same class has negative degree on
the strict transform of $C$ whenever $p\in C$. Thus
$\C\times C\subset Z_\lambda$. This irreducible divisor is a
component of $Z_\lambda$ since $Z_\lambda$ is proper.

As $S$ is simply connected, $\pi:\C\times S\to B$ is the universal
cover. If a closed analytic subset $A\subset B$ contained
$\pi(\C\times C)$, its inverse image would contain
$\C\times g^nC$ for every $n\in\Z$. For each $z\in\C$, the slice
of $\pi^{-1}(A)$ on $\{z\}\times S$ would then contain infinitely
many distinct irreducible curves. A proper analytic subset of the
compact surface $S$ has only finitely many irreducible components.
Thus every slice is the whole surface, and $A=B$.
Proposition~\ref{ample:descent} now gives the assertion.
\end{proof}

\begin{remark}
In Example~\ref{ex:monodromy} all fibres are projective rational
surfaces, so $\BK=B$ and $h^{2,0}=0$ throughout the family.
On each simply connected coordinate ball, Theorem~\ref{thm:ample}
gives the cone identification outside a countable union of proper
closed analytic sets in that ball. The orbit of the zero section
prevents a single such union on $B$ from working for all paths.
For the isotrivial family $(\C\times S)/\langle(z,p)\mapsto(z+1,gp)\rangle
\to\C/\Z$, the monodromy on $H^2(S,\Z)$ is also infinite. Since $g$
preserves $\mathcal K(S)$, we can take $F=\varnothing$ in this family.
\end{remark}

\end{document}